\documentclass[11pt,a4paper]{article}
\usepackage[T1]{fontenc}
\usepackage{lmodern,xcolor}
\usepackage{amsmath,amssymb,amsthm,mathtools}
\usepackage{tikz,needspace}
\usepackage[font=small,labelfont=bf,labelsep=period]{caption}
\definecolor{sea}{RGB}{24,125,115}
\definecolor{plane}{RGB}{34,78,104}
\definecolor{heightline}{RGB}{158,63,24}
\usepackage[margin=29mm]{geometry}
\usepackage{microtype}
\usepackage[round,authoryear]{natbib}
\usepackage[hidelinks]{hyperref}
\usepackage[nameinlink,noabbrev]{cleveref}
\setcitestyle{aysep={},yysep={,},citesep={;}}
\newcommand{\doi}[1]{\url{https://doi.org/#1}}
\newtheorem{theorem}{Theorem}[section]
\newtheorem{proposition}[theorem]{Proposition}
\newtheorem{corollary}[theorem]{Corollary}
\theoremstyle{remark}
\newtheorem{example}[theorem]{Example}

\newcommand{\R}{\mathbb R}
\newcommand{\E}{\mathbb E}
\newcommand{\Pp}{\mathbb P}
\newcommand{\B}{\ell}
\newcommand{\dd}{\,\mathrm d}
\newcommand{\one}{\mathbf 1}

\newcommand{\TM}{\mathrm{TM}}
\newcommand{\cx}{\mathrm{cx}}
\newcommand{\Simp}{\mathcal S}
\newcommand{\Law}{\mathcal L}
\numberwithin{equation}{section}

\title{H\"usler--Reiss meet Black--Scholes}
\hypersetup{pdftitle={H\"usler--Reiss meet Black--Scholes},
  pdfauthor={Ilya Molchanov, Michael Schmutz}}
\author{Ilya Molchanov\textsuperscript{1,*}
and Michael Schmutz\textsuperscript{2}}
\date{}

\begin{document}

\maketitle
\vspace{-2.2em}

\begin{center}\small
  \textsuperscript{1}Institute of Mathematical Statistics and
  Actuarial Science,
  University of Bern, Bern, Switzerland\\
  \textsuperscript{2}\'{E}cole Polytechnique F\'{e}d\'{e}rale de
    Lausanne (EPFL), Station 8, 1015, Lausanne,
    Switzerland: \href{mailto:m.schmutz@epfl.ch}{m.schmutz@epfl.ch}\\
  \textsuperscript{*}Corresponding author:
  \href{mailto:ilya.molchanov@unibe.ch}{ilya.molchanov@unibe.ch}
\end{center}

\begin{abstract}
A H\"usler--Reiss distribution is uniquely determined within
its family by its bivariate margins. We ask whether these
margins also determine the joint distribution among all
max-stable distributions with the same univariate margins.
The answer depends on the geometry of the variogram.
Represent its entries as squared Euclidean distances between
points whose affine span has dimension $q\ge1$. We show that
the margins of order $q+1$ determine the joint distribution
uniquely, whereas those of order $q$ leave infinitely many
possibilities, even if all extremal coefficients are known.

The uniqueness proof uses the connection between the
H\"usler--Reiss distribution and the Black--Scholes formula
for European call options. At unit forward price, integrating
the excess of the undiscounted call price over intrinsic value
with respect to log strike gives a relative entropy. For a
H\"usler--Reiss pair it equals half the squared distance
between the two points.

This connection also leads to an identification problem in
financial mathematics.
For two assets, the prices of individual calls and exchange
options at all strikes determine the joint distribution at
maturity under the pricing measure if they agree with those
of a one-factor Black--Scholes model. In contrast, if the
Gaussian log returns in the reference model have a
nonsingular covariance matrix, the same option prices
do not even determine the price of a call on the maximum
of the two assets.

We also derive sharp bounds on stable tail dependence
functions in terms of extremal coefficients and discuss
their interpretation in statistical decision theory.

\smallskip
\begin{center}
  \textit{Dedicated to J\"urg H\"usler on the occasion of
    his 80th birthday\\ and to the memory of Rolf-Dieter Rei\ss}
\end{center}
\end{abstract}



\section{Introduction}

Why do the same two normal probabilities appear in the H\"usler--Reiss
limit for Gaussian maxima \citep{HuslerReiss1989} and in the
Black--Scholes formula for a European call \citep{BlackScholes1973}?
The connection can be understood directly from the probabilistic
representations of the two formulas, without explicitly evaluating the
Gaussian integrals.

For $Z$ standard normal and $\Delta\ge0$, put
$L_\Delta=\exp(\Delta Z-\Delta^2/2)$. Consider the Black--Scholes model with
forward price $a$ and total volatility $\Delta=\sigma\sqrt{T}$, where
$\sigma$ is the annualized volatility and $T$ is the time to maturity
in years, so that $aL_\Delta$ becomes the asset price at time $T$ and
$a$ is its expectation. A
call pays the positive part of the difference between the asset proce
and the strike price $K$. Then the
undiscounted price of a call with strike $K$ is
$\E(aL_\Delta-K)_+$. The bivariate H\"usler--Reiss stable tail
dependence function arising in the limit for Gaussian maxima satisfies
\begin{equation}
  \label{eq:1}
  \B_\lambda(a,b)=\E\max(aL_{2\lambda},b)
  =b+\E(aL_{2\lambda}-b)_+ .
\end{equation}
This identity, including the correspondence $\Delta=2\lambda$,
was noted by \citet[Example~6.2, eq.~(6.3)]{MolchanovSchmutz2010}.
Here we use it to ask how much of a joint law can be recovered
from lower-dimensional observations. The answer depends on whether
the competing laws are themselves H\"usler--Reiss.

In Section~\ref{sec:limit} we derive \eqref{eq:1}
directly from the Gaussian array. Conditioning on one Gaussian
observation being at an extreme level, we show that the difference
between the two normalized observations converges in distribution to
$\log L_{2\lambda}$.  Integrating over the possible levels of the
conditioning observation then yields the expected maximum
$\E\max(aL_{2\lambda},b)$.

The formula suggests two distinct inverse problems. A multivariate
H\"usler--Reiss distribution is parametrized by a matrix $\Gamma$,
called the \emph{variogram}, whose entries 
determine the parameters $\lambda_{ij}$ of the bivariate margins by
$\Gamma_{ij}=4\lambda_{ij}^2$. Within this family, a single value of
the stable tail dependence function at known positive arguments for
each pair recovers the variogram, just as one call price recovers
implied volatility.

How do errors in the pairwise data affect the predicted joint stable
tail dependence function? Each increment variance $\Gamma_{ij}$ plays
the role of time in the Black--Scholes partial differential
equation. At full affine rank the derivative with respect to
$\Gamma_{ij}$ factors into the corresponding bivariate derivative and
a conditional probability under a change of measure. Given that
sites $i$ and $j$ tie, what is the probability that they also
beat all the other sites? This
factorization gives a sharp bound on the change of any extremal
coefficient in terms of changes in the pairwise coefficients.

The second question concerns identification beyond this family.
Which margins of a H\"usler--Reiss law determine it among all
simple max-stable laws?

Represent $\Gamma_{ij}$ as the squared distance between pairs of
points (sites) $v_1,\dots,v_d$ and let $q$ be the dimension of their affine span.
Theorem~\ref{thm:rank} gives the exact threshold $q+1$ for $q\ge1$.
Consider, for instance, a planar Gaussian storm model with
noncollinear observation sites. If the competing distributions
are restricted to the H\"usler--Reiss family, the pairwise
extremal coefficients determine the joint law uniquely.

The situation changes substantially if arbitrary simple
max-stable distributions are admitted as competitors.
Even knowledge of all bivariate margins and all extremal
coefficients leaves infinitely many possible joint laws.
However, uniqueness is restored by specifying, in addition,
one trivariate margin corresponding to three noncollinear
sites. In fact, once this trivariate margin is known, it
suffices to retain only the bivariate margins linking each
remaining site to each of the three selected sites.

The role of the affine rank is particularly transparent for
four sites. If they lie in a plane but not on a line, their
affine rank is two, and the trivariate margins determine the
joint law among all simple max-stable laws. If the four sites
form a nondegenerate tetrahedron, their affine rank is three,
and even all four trivariate margins together leave infinitely
many possible joint laws. More generally, if the $d$ sites
are affinely independent, then $q=d-1$, so that even all
proper margins together do not suffice for identification.

The proof of uniqueness reveals that considerably less
information is needed from the bivariate margins. In the
planar example, once the trivariate margin at three
noncollinear sites is known, it suffices to know three
relative entropies for each remaining site $i$, one from $i$
to each of the three selected sites. In fact, if these entropies
are finite, it suffices that their weighted sum agree with its
H\"usler--Reiss value. The weights are the affine coordinates of
$v_i$ with respect to the three selected points. Although some
weights may be negative, the excess of this sum over its
H\"usler--Reiss value is itself a relative entropy. Its vanishing
for each remaining site implies uniqueness
(Proposition~\ref{prop:projection}).

These relative entropies bring us back to option prices.
For a call with unit forward price, integrating the excess
of its undiscounted price over intrinsic value with respect
to log strike gives a relative entropy.
For a H\"usler--Reiss pair with indices $i$ and
$j$, this area equals $\Gamma_{ij}/2$, that is, half the squared
Euclidean distance between the corresponding points $v_i$ and $v_j$ in
the geometric representation of the variogram.
The distances to the points of a known margin determine both
the orthogonal projection of each remaining point onto their
affine span and its distance from that span. When the relative
entropies agree with their H\"usler--Reiss values, these distances
from the span give an upper bound on the remaining uncertainty.
If they all vanish, the joint law is determined.

For example, suppose that the prices of calls on each of two
assets and of options to exchange one for the other agree at all
strikes with a Black--Scholes model at a fixed maturity. Do they
also determine the price of a call on the maximum of the two
assets? If a single Gaussian factor drives both log returns, the
prices determine the entire joint law at maturity. If the covariance
matrix of the log returns is nonsingular, calls on the maximum
can have different prices at every strike outside a prescribed
closed set of positive strikes, even when the prices agree on
that set.

Section~\ref{sec:variogram} develops the Gaussian representation and
Section~\ref{sec:beyond} proves the identification results.
Section~\ref{sec:bounds} asks what can be recovered if one retains
only extremal coefficients. A coupling of angular measures gives a
simultaneous upper bound. We characterize when a simultaneous lower
bound is attained and obtain sharp bounds at individual arguments by
linear programming. Section~\ref{sec:statistics} gives a statistical
interpretation. Under a uniform prior, the normalized angular
measure is the law of the posterior probabilities. This gives the
bounds a direct meaning in terms of the information available to
a statistician.

\section{From Gaussian maxima to a Black--Scholes payoff}
\label{sec:limit}

Let $(X_{ni},Y_{ni})$, $1\le i\le n$, be independent copies of a
bivariate normal vector with standard normal margins and correlation
$\rho_n$. Write $\phi$ and $\Phi$ for the standard normal density and
distribution function. Choose $u_n>0$ so that $n\phi(u_n)=u_n$, and
normalize the two maxima as
\[
  M_{n,1}=u_n\bigl(\max_{i\le n}X_{ni}-u_n\bigr),\qquad
  M_{n,2}=u_n\bigl(\max_{i\le n}Y_{ni}-u_n\bigr).
\]
We give the bivariate limit of \citet{HuslerReiss1989} in a form that
exhibits the option payoff before the normal integrals are evaluated.

\begin{proposition}\label{prop:limitpayoff}
  Suppose $(1-\rho_n)\log n\to\lambda^2$ with $0\le\lambda<\infty$.
  Put $\Delta=2\lambda$ and $L_\Delta=\exp(\Delta Z-\Delta^2/2)$,
  where $Z\sim N(0,1)$. Then for $x,y\in\R$,
  \begin{equation}\label{eq:hr-limit-payoff}
    \lim_{n\to\infty}\Pp\{M_{n,1}\le x,\,M_{n,2}\le y\}
    =\exp\{-\B_\lambda(e^{-x},e^{-y})\},\qquad
    \B_\lambda(a,b)=\E\max(aL_\Delta,b).
  \end{equation}
  In particular, $\B_\lambda$ is the stable tail dependence function
  of the limit after transforming its Gumbel margins to unit Fr\'echet
  margins.
\end{proposition}
\begin{proof}
  For a single pair put $U=u_n(X_{n1}-u_n)$ and $V=u_n(Y_{n1}-u_n)$.
  Think of $V$ as a height and $U-V$ as the gap between the two
  observations. Given $V=t$, Gaussian regression gives
  \[
    U-V\ \stackrel{\rm law}{=}\
    -(1-\rho_n)(u_n^2+t)+u_n\sqrt{1-\rho_n^2}\,Z,
  \]
  which converges in distribution to $D=\Delta Z-\Delta^2/2$.
  Indeed, taking logarithms in $n\phi(u_n)=u_n$ gives
  $u_n^2+2\log u_n=2\log n-\log(2\pi)$, so $u_n^2\sim2\log n$.
  Since $\rho_n\to1$, for each fixed $t$ we have
  \[
    (1-\rho_n)(u_n^2+t)\longrightarrow 2\lambda^2,\qquad
    u_n^2(1-\rho_n^2)=(1+\rho_n)(1-\rho_n)u_n^2
      \longrightarrow 4\lambda^2 .
  \]
  Regression towards the mean supplies the negative half-variance
  in $D$, so that $\E e^D=1$.

  Let $p_n=\Pp\{U>x\text{ or }V>y\}$ for a single pair.
  Count first the pairs with $U>x$, then those with
  $V>y$ and $U\le x$. Conditioning on $V$ in the second term gives
  \[
    n p_n=\int_x^\infty n f_n(t)\,\dd t
      +\int_y^\infty n f_n(t)
          \Pp\{U-V\le x-t\mid V=t\}\,\dd t ,
  \]
  where $f_n$ is the common density of $U$ and $V$. Since
  $n f_n(t)=e^{-t-t^2/(2u_n^2)}\le e^{-t}$, dominated convergence
  on the two half-lines gives
  \[
    n p_n\longrightarrow e^{-x}
       +\int_y^\infty e^{-t}\Pp\{t+D\le x\}\,\dd t .
  \]
  When $\Delta=0$, the conditional probabilities converge for
  every $t\ne x$, which suffices.

  To combine the two terms, use $\E e^D=1$ to write the first as
  $\E\int_{x-D}^\infty e^{-t}\,\dd t$. For a given gap $D$, this
  integral covers $t>x-D$, while the second term counts the
  remaining heights $y<t\le x-D$. Their union is the interval
  $(\min(x-D,y),\infty)$. Thus
  \[
    \lim_{n\to\infty} n p_n
      =\E\int_{\min(x-D,y)}^\infty e^{-t}\,\dd t
      =\E\max\{e^{-x}e^D,e^{-y}\}.
  \]
  By independence within the row, the probability of no exceedance
  is $(1-p_n)^n$, proving~\eqref{eq:hr-limit-payoff}.
\end{proof}

In the Black--Scholes model with constant interest rate $r$, forward
price $F$ and time to maturity $T$, the terminal asset price under the
pricing measure has the law of $F L_\Delta$, with
$\Delta=\sigma\sqrt T$ for volatility $\sigma$
\citep{BlackScholes1973,Merton1973}. Its mean is $F$.  For a European
call with strike $K$ and time-zero price
$C_0(F,K)=e^{-rT}\E(F L_\Delta-K)_+$,
\begin{equation}\label{eq:call-exponent}
  \B_{\sigma\sqrt T/2}(F,K)
  =\E\max(F L_\Delta,K)
  =K+\E(F L_\Delta-K)_+
  =K+e^{rT}C_0(F,K).
\end{equation}

For $a,b,\Delta>0$, put $c=\Delta/2+\log(b/a)/\Delta$. Then
$aL_\Delta\le b$ exactly when $Z\le c$. The identity
$e^{\Delta z-\Delta^2/2}\phi(z)=\phi(z-\Delta)$ gives
\[
  \E\max(aL_\Delta,b)=b\Phi(c)+a\int_c^\infty\phi(z-\Delta)\,\dd z
  =b\Phi(c)+a\Phi(\Delta-c).
\]
In terms of the H\"usler--Reiss parameter this reads
\begin{equation}\label{eq:master}
  \B_\lambda(a,b)=a\Phi\!\left(\lambda+\frac{\log(a/b)}{2\lambda}\right)
  +b\Phi\!\left(\lambda+\frac{\log(b/a)}{2\lambda}\right),
  \qquad \lambda=\Delta/2 .
\end{equation}
The expectation gives the boundary values $\B_0(a,b)=\max(a,b)$,
$\B_\lambda(a,0)=a$ and $\B_\lambda(0,b)=b$. In particular,
\begin{equation}\label{eq:atm}
  \B_\lambda(1,1)=2\Phi(\lambda),\qquad
  e^{rT}C_0(F,F)/F=2\Phi(\lambda)-1,\quad 2\lambda=\sigma\sqrt T .
\end{equation}

\section{Recovering the variogram from pairwise maxima}
\label{sec:variogram}

Let $d\ge2$, $D=\{1,\ldots,d\}$ and let $\eta=(\eta_j)_{j\in D}$ be a
nonnegative random vector with $\E\eta_j=1$. The expected maximum
\begin{equation}\label{eq:spectral}
  \ell(x)=\E\max_{j\in D}x_j\eta_j,\qquad x\in[0,\infty)^d,
\end{equation}
is the \emph{stable tail dependence function} of a max-stable vector
$Y$ with unit Fr\'echet margins,
\[
  \Pp\{Y_j\le z_j,\ j\in D\}
  =\exp\{-\ell(1/z_1,\ldots,1/z_d)\},\qquad z_j>0.
\]
Every such function has a spectral generator $\eta$ as
in~\eqref{eq:spectral}
\citep{Pickands1981,BeirlantEtAl2004,Molchanov2008}.  Write
$\theta(A)=\ell(\one_A)$ for the \emph{extremal coefficient} of
$A\subseteq D$, where $\one_A$ is its indicator vector. In particular,
$\theta(\varnothing)=0$ and $\theta(\{j\})=1$. For a generic $\ell$, write
$\ell_{ij}(a,b)=\ell(ae_i+be_j)$ for its bivariate margin
with indices $i\ne j$, where $e_i$ is the $i$th coordinate
vector.

\subsection{Gaussian increments and storm profiles}

For a centered Gaussian vector $G$ put
$\eta_j=\exp\{G_j-\operatorname{Var}(G_j)/2\}$. Denote
\[
  \Gamma_{ij}=\operatorname{Var}(G_i-G_j).
\]
Then the function in~\eqref{eq:spectral} is the \emph{H\"usler--Reiss
function $\ell_\Gamma$}, see
\citep{HuslerReiss1989,KabluchkoSchlatherDeHaan2009}.  In the
bivariate case, we also use the classical scalar parametrization
$\ell_\lambda$, where $\lambda=\sqrt{\Gamma_{12}}/2$.

To see why only $\Gamma$ enters, let $Q$ denote the underlying law (so
that $\E_Q\eta_j=1$ for all $j\in D$) and introduce the tilted
probabilities $\dd P_j=\eta_j\dd Q$.  Under $P_j$ the log ratios
$(\log(\eta_k/\eta_j))_{k\ne j}$ are Gaussian with means
$-\Gamma_{jk}/2$ and covariance matrix
\begin{equation}\label{eq:gram}
  C^{(j)}_{kl}
  =\tfrac12(\Gamma_{jk}+\Gamma_{jl}-\Gamma_{kl}),\qquad k,l\ne j .
\end{equation}
Indeed, exponential tilting adds $\operatorname{Cov}_Q(G_k,G_j)$
to the mean of $G_k$ and leaves the covariance matrix unchanged.
Factoring out $\eta_j$ in~\eqref{eq:spectral} gives the representation
\[
  \ell_\Gamma(x)=\E_{P_j}\max_k x_k\,\eta_k/\eta_j .
\]
In particular, for $\Delta_{ij}=\sqrt{\Gamma_{ij}}$, the bivariate
marginals of $\ell_\Gamma$ are
\begin{equation}\label{eq:pair}
  \ell^\Gamma_{ij}(a,b)=\E\max(aL_{\Delta_{ij}},b)
  =\B_{\Delta_{ij}/2}(a,b).
\end{equation}
Thus the standard deviation of an increment plays precisely the role
of total volatility in~\eqref{eq:call-exponent}.

The same change of measure gives the contribution of each coordinate
to the maximum. If all $x_j>0$ and all off-diagonal $\Gamma_{jk}>0$,
ties have probability zero. Since the event that the $j$th coordinate
attains the maximum is determined by the $d-1$ ratios $\eta_k/\eta_j$,
$k\ne j$, its probability under $P_j$ can be expressed in terms of a
$(d-1)$-dimensional Gaussian distribution. Denoting by
$\Phi_{C^{(j)}}$ the distribution function of the possibly singular
centered Gaussian vector with covariance matrix $C^{(j)}$ given
by~\eqref{eq:gram}, we obtain
\begin{align}
  \partial_j\ell_\Gamma(x)
  &=P_j\{x_j\eta_j\ge x_k\eta_k \text{ for all }k\}
    =\Phi_{C^{(j)}}\!\left(
    \left(\tfrac12\Gamma_{jk}+\log(x_j/x_k)\right)_{k\ne j}\right),
    \label{eq:sites}\\
  \ell_\Gamma(x)
  &=\sum_{j\in D}x_j\partial_j\ell_\Gamma(x).
    \notag
\end{align}
Indeed, since ties occur with probability zero,
\begin{displaymath}
  \frac{\partial}{\partial x_j}\max_{k\in D}x_k\eta_k
  =\eta_j\one_{\{x_j\eta_j\ge x_k\eta_k
                    \text{ for all }k\}}
  \quad Q\text{-almost surely}.
\end{displaymath}
The difference quotients are bounded by $\eta_j$, so dominated
convergence and the identity $\dd P_j=\eta_j\dd Q$ yield the
first equality in~\eqref{eq:sites}. Under $P_j$ the random vector
\begin{displaymath}
  \left(\log(\eta_k/\eta_j)+\tfrac12\Gamma_{jk}\right)_{k\ne j}
\end{displaymath}
is centered Gaussian with covariance matrix $C^{(j)}$ given
by~\eqref{eq:gram}. Since $x_j\eta_j\ge x_k\eta_k$ if and only if
$\log(\eta_k/\eta_j)\le\log(x_j/x_k)$, the second equality
follows. Finally, the representation of $\ell_\Gamma$ as a sum
follows from Euler's identity for differentiable homogeneous functions
of degree one.

To evaluate $\ell_\Gamma$ on the boundary of $[0,\infty)^d$,
omit indices with zero weights. If $\Gamma_{ij}=0$,
then $\eta_i=\eta_j$ almost surely, so the two terms in the
maximum can be replaced by the single term
$\max(x_i,x_j)\eta_i$.

This construction has a spatial interpretation. In the Gaussian storm
model of R.~L.~Smith
(\href{https://rls.sites.oasis.unc.edu/postscript/rs/spatex.pdf}{\emph{Max-stable
    processes and spatial extremes}}, 1990, Section~3), the stable
tail dependence function at observation points $\mu_j\in\R^p$ is
\begin{equation}\label{eq:smith}
  \int_{\R^p}\max_j x_j\varphi_\Sigma(y-\mu_j)\,\dd y
  =\ell_\Gamma(x),\qquad
  \Gamma_{ij}=(\mu_i-\mu_j)^\top\Sigma^{-1}(\mu_i-\mu_j),
\end{equation}
where $\varphi_\Sigma$ is the density of $N_p(0,\Sigma)$ with $\Sigma$
positive definite \citep{GentonMaSang2011,DavisonPadoanRibatet2012}.
Indeed, division by $\varphi_\Sigma(y)$ gives the factors
$\exp\{v_j^\top Z-\|v_j\|^2/2\}$ with $v_j=\Sigma^{-1/2}\mu_j$ and
$Z=\Sigma^{-1/2}y$ standard normal under the reference density.

By Schoenberg's theorem \citep{Schoenberg1935}, a finite symmetric
matrix $\Gamma$ with zero diagonal is a variogram if and only if
it is conditionally negative semidefinite, that is,
$b^\top\Gamma b\le0$ whenever $\sum_j b_j=0$.
Equivalently, $\Gamma_{ij}=\|v_i-v_j\|^2$ for some points
$v_1,\ldots,v_d$ in a Euclidean space.
Thus every finite variogram admits the representation
\eqref{eq:smith} with $\Sigma=I$.
We call the dimension $q$ of the affine span of
$v_1,\ldots,v_d$ the \emph{affine rank} of the variogram.
In particular, $q=d-1$ if and only if these points are
affinely independent.

\subsection{Pairwise inversion and compatibility conditions}
\label{sec:pairw-invers-comp}

For given $a,b>0$, the map $\Delta\mapsto\B_{\Delta/2}(a,b)$
is continuous and strictly increasing from $\max(a,b)$ to the
limit $a+b$. In fact, put $d_\pm=\Delta/2\pm\log(a/b)/\Delta$.
Since $d_+^2-d_-^2=2\log(a/b)$, the standard normal density
$\phi$ satisfies $a\phi(d_+)=b\phi(d_-)$. Differentiating
\eqref{eq:master} therefore gives
\begin{equation}\label{eq:vega}
  \frac{\dd}{\dd\Delta}\B_{\Delta/2}(a,b)=a\phi(d_+)>0,\qquad \Delta>0 .
\end{equation}
The endpoint values follow from~\eqref{eq:hr-limit-payoff} and
\eqref{eq:master}. Thus, within the H\"usler--Reiss family, the value
of $\ell_{ij}(a,b)$ at a single pair of known positive weights $a,b$
uniquely determines the distance
$\Delta_{ij}=\sqrt{\Gamma_{ij}}=\|v_i-v_j\|$.  The remaining question
is whether the distances recovered separately for all pairs can be
realized simultaneously by a single configuration of points in a
Euclidean space.

\begin{proposition}\label{prop:ident}
  For each pair $i<j$, let $a_{ij},b_{ij}>0$ and suppose that the
  prescribed value $q_{ij}$ of $\ell_{ij}(a_{ij},b_{ij})$ satisfies
  \begin{displaymath}
    \max(a_{ij},b_{ij})\le q_{ij}<a_{ij}+b_{ij}.
  \end{displaymath}
  Let $\Delta_{ij}\ge0$ be the unique solution of
  $\B_{\Delta_{ij}/2}(a_{ij},b_{ij})=q_{ij}$.  There exists a
  H\"usler--Reiss distribution with finite variogram and the
  prescribed values of its bivariate stable tail dependence functions
  if and only if the symmetric matrix $\Gamma$ defined by
  $\Gamma_{ij}=\Delta_{ij}^2$ for $i<j$ and $\Gamma_{ii}=0$ is
  conditionally negative semidefinite.  In this case, the distribution
  is unique within the H\"usler--Reiss family. In particular, for
  $a_{ij}=b_{ij}=1$ we recover the variogram from the pairwise
  extremal coefficients by
  \begin{equation}
    \label{eq:recover}
    \Gamma_{ij}=4\bigl(\Phi^{-1}\bigl(\theta(\{i,j\})/2\bigr)\bigr)^2 .
  \end{equation}
\end{proposition}
\begin{proof}
  Equation~\eqref{eq:vega} gives unique solutions.  The variogram
  criterion and~\eqref{eq:pair} give necessity and
  sufficiency. Equation~\eqref{eq:atm} gives~\eqref{eq:recover}.
\end{proof}

At unequal weights one can also invert the formula by a first-passage
quantile. Write $h=|\log(a/b)|$, $m=\min(a,b)$, and let $G_h$ be the
distribution function of the time at which a standard Brownian motion
with drift $h/2$ first reaches one. Adapting the identity of
\citet[Section~2]{Schadner2026} gives
\begin{equation}\label{eq:passage}
 \frac{a+b-\ell_{ij}(a,b)}{m}
 =\Phi\left(\frac h\Delta-\frac\Delta2\right)
  +e^h\Phi\left(-\frac h\Delta-\frac\Delta2\right)
 =G_h(4/\Gamma_{ij}),\qquad \Delta=\sqrt{\Gamma_{ij}}>0 .
\end{equation}
The first equality follows from~\eqref{eq:master} and the second from
the reflection formula for Brownian motion with drift. Thus
$\Gamma_{ij}$ is four divided by the corresponding quantile, with
$G_h^{-1}(1)=\infty$. At $h=0$ this gives~\eqref{eq:recover}.


\subsection{The Black--Scholes equation and the variogram}
\label{sec:hrpde}

Let $C(t,S)$ be the price at time $t$ of a European call with
strike $K>0$ and maturity $T$ on a stock paying no dividends.
Here $S$ is the current stock price. For constant interest rate $r$
and volatility $\sigma>0$, the Black--Scholes equation is
\begin{displaymath}
  \frac{\partial C}{\partial t}
  +\frac{\sigma^2 S^2}{2}\frac{\partial^2 C}{\partial S^2}
  +rS\frac{\partial C}{\partial S}-rC=0,
  \qquad C(T,S)=(S-K)_+,
\end{displaymath}
see \citet{BlackScholes1973}. The present value
$Ke^{-r(T-t)}$ of the strike also satisfies this equation, with
boundary value $K$. Hence their sum $V(t,S)=C(t,S)+Ke^{-r(T-t)}$
satisfies the same equation with boundary value $\max(S,K)$.

Write $\tau=T-t$ and $s=\sigma^2\tau=4\lambda^2$. By
\eqref{eq:call-exponent}, the forward price $Se^{r\tau}$ and
the homogeneity of $\B_\lambda$ give
\begin{displaymath}
  V(t,S)=e^{-r\tau}\B_{\sigma\sqrt{\tau}/2}(Se^{r\tau},K)
  =\B_{\sigma\sqrt{\tau}/2}(S,Ke^{-r\tau}).
\end{displaymath}
Thus the natural time variable for $\B_\lambda$ is the total variance
$s$. Put $a=S$, $b=Ke^{-r\tau}$ and $u(s,a,b)=\B_{\sqrt{s}/2}(a,b)$,
so that $V(t,S)=u(s,a,b)$.  Then $\partial_t s=-\sigma^2$ and
$\partial_t b=rb$.  Substitution into the Black--Scholes equation
gives
\[
  0=\sigma^2\bigl(\tfrac12 a^2 u_{aa}-u_s\bigr)
  +r(a u_a+b u_b-u).
\]
The coefficient of $r$ vanishes by homogeneity of $u$, so the first
coefficient also vanishes. Differentiating $a u_a+b u_b=u$ in $a$ and
$b$ gives the last two equalities in
\begin{equation}\label{eq:hr-bspair}
  \frac{\partial u}{\partial s}
  =\frac{a^2}{2}\frac{\partial^2 u}{\partial a^2}
  =\frac{b^2}{2}\frac{\partial^2 u}{\partial b^2}
  =-\frac{ab}{2}\frac{\partial^2 u}{\partial a\,\partial b},
  \qquad s,a,b>0.
\end{equation}
The boundary condition becomes $u(0,a,b)=\max(a,b)$, corresponding
to complete dependence.

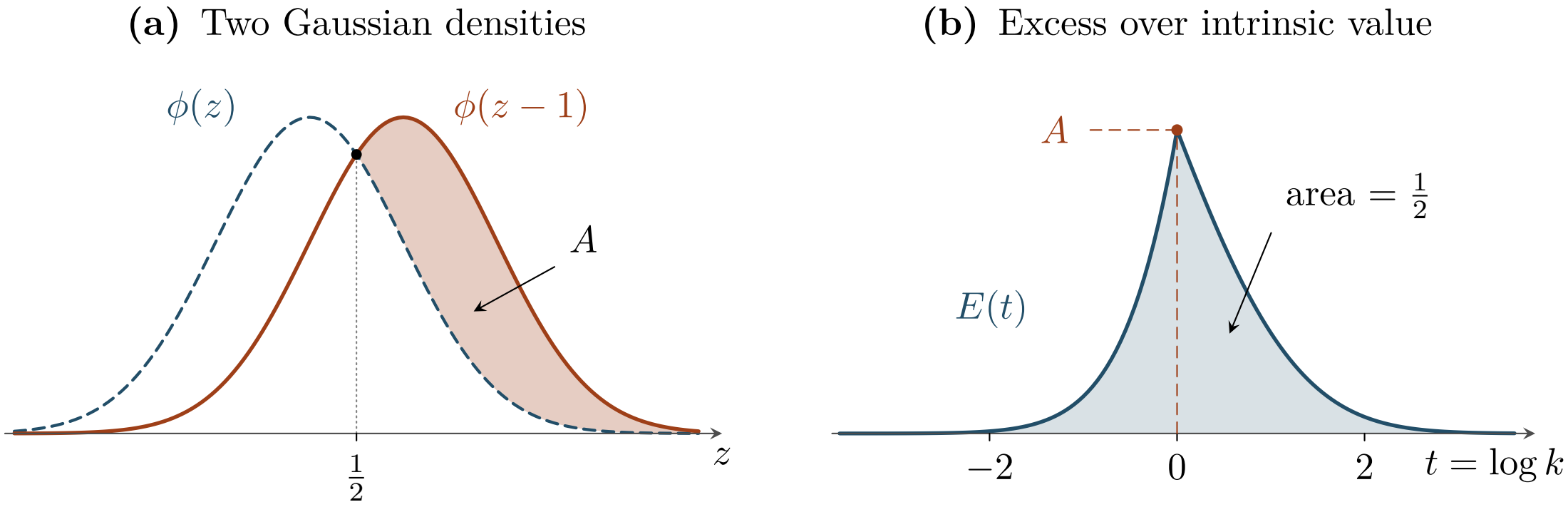
\begin{figure}[htbp]
  \centering
\begin{tikzpicture}[font=\small,line join=round,line cap=round,>=stealth]
\begin{scope}[x=.87cm,y=7.35cm]
 \node at (.5,.515) {\textbf{(a)}\enspace Two Gaussian densities};
 \fill[heightline!26] plot coordinates {
    (0.50000,0.352065) (0.54932,0.360417) (0.59865,0.368071) (0.64797,0.374973) (0.69730,0.381077)
    (0.74662,0.386339) (0.79595,0.390723) (0.84527,0.394195) (0.89459,0.396732) (0.94392,0.398315)
    (0.99324,0.398933) (1.04257,0.398581) (1.09189,0.397261) (1.14122,0.394984) (1.19054,0.391766)
    (1.23986,0.387629) (1.28919,0.382604) (1.33851,0.376727) (1.38784,0.370039) (1.43716,0.362586)
    (1.48649,0.354420) (1.53581,0.345596) (1.58514,0.336173) (1.63446,0.326212) (1.68378,0.315777)
    (1.73311,0.304933) (1.78243,0.293746) (1.83176,0.282282) (1.88108,0.270606) (1.93041,0.258783)
    (1.97973,0.246875) (2.02905,0.234942) (2.07838,0.223043) (2.12770,0.211233) (2.17703,0.199561)
    (2.22635,0.188076) (2.27568,0.176822) (2.32500,0.165837) (2.37432,0.155156) (2.42365,0.144811)
    (2.47297,0.134827) (2.52230,0.125226) (2.57162,0.116027) (2.62095,0.107242) (2.67027,0.098881)
    (2.71959,0.090950) (2.76892,0.083453) (2.81824,0.076387) (2.86757,0.069750) (2.91689,0.063534)
    (2.96622,0.057732) (3.01554,0.052332) (3.06486,0.047322) (3.11419,0.042688) (3.16351,0.038414)
    (3.21284,0.034484) (3.26216,0.030881) (3.31149,0.027587) (3.36081,0.024584) (3.41014,0.021855)
    (3.45946,0.019382) (3.50878,0.017147) (3.55811,0.015133) (3.60743,0.013323) (3.65676,0.011701)
    (3.70608,0.010251) (3.75541,0.008959) (3.80473,0.007811) (3.85405,0.006794) (3.90338,0.005894)
    (3.95270,0.005102) (4.00203,0.004405) (4.05135,0.003794) (4.10068,0.003260) (4.15000,0.002794)} -- plot coordinates {
    (4.15000,0.000073) (4.10068,0.000089) (4.05135,0.000109) (4.00203,0.000133) (3.95270,0.000162)
    (3.90338,0.000196) (3.85405,0.000237) (3.80473,0.000287) (3.75541,0.000346) (3.70608,0.000415)
    (3.65676,0.000498) (3.60743,0.000596) (3.55811,0.000711) (3.50878,0.000846) (3.45946,0.001005)
    (3.41014,0.001190) (3.36081,0.001407) (3.31149,0.001658) (3.26216,0.001950) (3.21284,0.002288)
    (3.16351,0.002678) (3.11419,0.003126) (3.06486,0.003640) (3.01554,0.004229) (2.96622,0.004902)
    (2.91689,0.005667) (2.86757,0.006536) (2.81824,0.007520) (2.76892,0.008631) (2.71959,0.009882)
    (2.67027,0.011287) (2.62095,0.012860) (2.57162,0.014617) (2.52230,0.016574) (2.47297,0.018747)
    (2.42365,0.021153) (2.37432,0.023810) (2.32500,0.026736) (2.27568,0.029948) (2.22635,0.033465)
    (2.17703,0.037304) (2.12770,0.041482) (2.07838,0.046016) (2.02905,0.050922) (1.97973,0.056213)
    (1.93041,0.061904) (1.88108,0.068005) (1.83176,0.074526) (1.78243,0.081474) (1.73311,0.088853)
    (1.68378,0.096665) (1.63446,0.104908) (1.58514,0.113578) (1.53581,0.122665) (1.48649,0.132158)
    (1.43716,0.142039) (1.38784,0.152287) (1.33851,0.162879) (1.28919,0.173784) (1.23986,0.184968)
    (1.19054,0.196394) (1.14122,0.208019) (1.09189,0.219797) (1.04257,0.231677) (0.99324,0.243606)
    (0.94392,0.255526) (0.89459,0.267379) (0.84527,0.279102) (0.79595,0.290630) (0.74662,0.301900)
    (0.69730,0.312844) (0.64797,0.323398) (0.59865,0.333495) (0.54932,0.343071) (0.50000,0.352065)} -- cycle;
 \draw[plane,thick,dash pattern=on 3pt off 2pt] plot coordinates {
    (-3.15000,0.002794) (-3.10000,0.003267) (-3.05000,0.003810) (-3.00000,0.004432) (-2.95000,0.005143)
    (-2.90000,0.005953) (-2.85000,0.006873) (-2.80000,0.007915) (-2.75000,0.009094) (-2.70000,0.010421)
    (-2.65000,0.011912) (-2.60000,0.013583) (-2.55000,0.015449) (-2.50000,0.017528) (-2.45000,0.019837)
    (-2.40000,0.022395) (-2.35000,0.025218) (-2.30000,0.028327) (-2.25000,0.031740) (-2.20000,0.035475)
    (-2.15000,0.039550) (-2.10000,0.043984) (-2.05000,0.048792) (-2.00000,0.053991) (-1.95000,0.059595)
    (-1.90000,0.065616) (-1.85000,0.072065) (-1.80000,0.078950) (-1.75000,0.086277) (-1.70000,0.094049)
    (-1.65000,0.102265) (-1.60000,0.110921) (-1.55000,0.120009) (-1.50000,0.129518) (-1.45000,0.139431)
    (-1.40000,0.149727) (-1.35000,0.160383) (-1.30000,0.171369) (-1.25000,0.182649) (-1.20000,0.194186)
    (-1.15000,0.205936) (-1.10000,0.217852) (-1.05000,0.229882) (-1.00000,0.241971) (-0.95000,0.254059)
    (-0.90000,0.266085) (-0.85000,0.277985) (-0.80000,0.289692) (-0.75000,0.301137) (-0.70000,0.312254)
    (-0.65000,0.322972) (-0.60000,0.333225) (-0.55000,0.342944) (-0.50000,0.352065) (-0.45000,0.360527)
    (-0.40000,0.368270) (-0.35000,0.375240) (-0.30000,0.381388) (-0.25000,0.386668) (-0.20000,0.391043)
    (-0.15000,0.394479) (-0.10000,0.396953) (-0.05000,0.398444) (0.00000,0.398942) (0.05000,0.398444)
    (0.10000,0.396953) (0.15000,0.394479) (0.20000,0.391043) (0.25000,0.386668) (0.30000,0.381388)
    (0.35000,0.375240) (0.40000,0.368270) (0.45000,0.360527) (0.50000,0.352065) (0.55000,0.342944)
    (0.60000,0.333225) (0.65000,0.322972) (0.70000,0.312254) (0.75000,0.301137) (0.80000,0.289692)
    (0.85000,0.277985) (0.90000,0.266085) (0.95000,0.254059) (1.00000,0.241971) (1.05000,0.229882)
    (1.10000,0.217852) (1.15000,0.205936) (1.20000,0.194186) (1.25000,0.182649) (1.30000,0.171369)
    (1.35000,0.160383) (1.40000,0.149727) (1.45000,0.139431) (1.50000,0.129518) (1.55000,0.120009)
    (1.60000,0.110921) (1.65000,0.102265) (1.70000,0.094049) (1.75000,0.086277) (1.80000,0.078950)
    (1.85000,0.072065) (1.90000,0.065616) (1.95000,0.059595) (2.00000,0.053991) (2.05000,0.048792)
    (2.10000,0.043984) (2.15000,0.039550) (2.20000,0.035475) (2.25000,0.031740) (2.30000,0.028327)
    (2.35000,0.025218) (2.40000,0.022395) (2.45000,0.019837) (2.50000,0.017528) (2.55000,0.015449)
    (2.60000,0.013583) (2.65000,0.011912) (2.70000,0.010421) (2.75000,0.009094) (2.80000,0.007915)
    (2.85000,0.006873) (2.90000,0.005953) (2.95000,0.005143) (3.00000,0.004432) (3.05000,0.003810)
    (3.10000,0.003267) (3.15000,0.002794) (3.20000,0.002384) (3.25000,0.002029) (3.30000,0.001723)
    (3.35000,0.001459) (3.40000,0.001232) (3.45000,0.001038) (3.50000,0.000873) (3.55000,0.000732)
    (3.60000,0.000612) (3.65000,0.000510) (3.70000,0.000425) (3.75000,0.000353) (3.80000,0.000292)
    (3.85000,0.000241) (3.90000,0.000199) (3.95000,0.000163) (4.00000,0.000134) (4.05000,0.000109)
    (4.10000,0.000089) (4.15000,0.000073)};
 \draw[heightline,line width=1pt] plot coordinates {
    (-3.15000,0.000073) (-3.10000,0.000089) (-3.05000,0.000109) (-3.00000,0.000134) (-2.95000,0.000163)
    (-2.90000,0.000199) (-2.85000,0.000241) (-2.80000,0.000292) (-2.75000,0.000353) (-2.70000,0.000425)
    (-2.65000,0.000510) (-2.60000,0.000612) (-2.55000,0.000732) (-2.50000,0.000873) (-2.45000,0.001038)
    (-2.40000,0.001232) (-2.35000,0.001459) (-2.30000,0.001723) (-2.25000,0.002029) (-2.20000,0.002384)
    (-2.15000,0.002794) (-2.10000,0.003267) (-2.05000,0.003810) (-2.00000,0.004432) (-1.95000,0.005143)
    (-1.90000,0.005953) (-1.85000,0.006873) (-1.80000,0.007915) (-1.75000,0.009094) (-1.70000,0.010421)
    (-1.65000,0.011912) (-1.60000,0.013583) (-1.55000,0.015449) (-1.50000,0.017528) (-1.45000,0.019837)
    (-1.40000,0.022395) (-1.35000,0.025218) (-1.30000,0.028327) (-1.25000,0.031740) (-1.20000,0.035475)
    (-1.15000,0.039550) (-1.10000,0.043984) (-1.05000,0.048792) (-1.00000,0.053991) (-0.95000,0.059595)
    (-0.90000,0.065616) (-0.85000,0.072065) (-0.80000,0.078950) (-0.75000,0.086277) (-0.70000,0.094049)
    (-0.65000,0.102265) (-0.60000,0.110921) (-0.55000,0.120009) (-0.50000,0.129518) (-0.45000,0.139431)
    (-0.40000,0.149727) (-0.35000,0.160383) (-0.30000,0.171369) (-0.25000,0.182649) (-0.20000,0.194186)
    (-0.15000,0.205936) (-0.10000,0.217852) (-0.05000,0.229882) (0.00000,0.241971) (0.05000,0.254059)
    (0.10000,0.266085) (0.15000,0.277985) (0.20000,0.289692) (0.25000,0.301137) (0.30000,0.312254)
    (0.35000,0.322972) (0.40000,0.333225) (0.45000,0.342944) (0.50000,0.352065) (0.55000,0.360527)
    (0.60000,0.368270) (0.65000,0.375240) (0.70000,0.381388) (0.75000,0.386668) (0.80000,0.391043)
    (0.85000,0.394479) (0.90000,0.396953) (0.95000,0.398444) (1.00000,0.398942) (1.05000,0.398444)
    (1.10000,0.396953) (1.15000,0.394479) (1.20000,0.391043) (1.25000,0.386668) (1.30000,0.381388)
    (1.35000,0.375240) (1.40000,0.368270) (1.45000,0.360527) (1.50000,0.352065) (1.55000,0.342944)
    (1.60000,0.333225) (1.65000,0.322972) (1.70000,0.312254) (1.75000,0.301137) (1.80000,0.289692)
    (1.85000,0.277985) (1.90000,0.266085) (1.95000,0.254059) (2.00000,0.241971) (2.05000,0.229882)
    (2.10000,0.217852) (2.15000,0.205936) (2.20000,0.194186) (2.25000,0.182649) (2.30000,0.171369)
    (2.35000,0.160383) (2.40000,0.149727) (2.45000,0.139431) (2.50000,0.129518) (2.55000,0.120009)
    (2.60000,0.110921) (2.65000,0.102265) (2.70000,0.094049) (2.75000,0.086277) (2.80000,0.078950)
    (2.85000,0.072065) (2.90000,0.065616) (2.95000,0.059595) (3.00000,0.053991) (3.05000,0.048792)
    (3.10000,0.043984) (3.15000,0.039550) (3.20000,0.035475) (3.25000,0.031740) (3.30000,0.028327)
    (3.35000,0.025218) (3.40000,0.022395) (3.45000,0.019837) (3.50000,0.017528) (3.55000,0.015449)
    (3.60000,0.013583) (3.65000,0.011912) (3.70000,0.010421) (3.75000,0.009094) (3.80000,0.007915)
    (3.85000,0.006873) (3.90000,0.005953) (3.95000,0.005143) (4.00000,0.004432) (4.05000,0.003810)
    (4.10000,0.003267) (4.15000,0.002794)};
 \draw[black!50,densely dotted] (.5,0)--(.5,.352065);
 \fill[black] (.5,.352065) circle(1.4pt);
 \draw[->,black!70] (-3.25,0)--(4.4,0) node[below,text=black] {$z$};
 \draw (.5,0)--(.5,-.009) node[below] {$\tfrac12$};
 \node[plane] at (-1.15,.411) {$\phi(z)$};
 \node[heightline] at (2.26,.411) {$\phi(z-1)$};
 \node (price) at (2.92,.245) {$A$};
 \draw[->,thin] (price.south west) -- (1.75,.154);
\end{scope}
\begin{scope}[shift={(8.05cm,0)},x=.87cm,y=7.35cm]
 \node at (0,.515) {\textbf{(b)}\enspace Excess over intrinsic value};
 \fill[plane!17] plot coordinates {
    (-3.60000,0.000006) (-3.55000,0.000007) (-3.50000,0.000009) (-3.45000,0.000011) (-3.40000,0.000014)
    (-3.35000,0.000018) (-3.30000,0.000022) (-3.25000,0.000027) (-3.20000,0.000034) (-3.15000,0.000041)
    (-3.10000,0.000051) (-3.05000,0.000062) (-3.00000,0.000077) (-2.95000,0.000094) (-2.90000,0.000114)
    (-2.85000,0.000139) (-2.80000,0.000169) (-2.75000,0.000204) (-2.70000,0.000247) (-2.65000,0.000298)
    (-2.60000,0.000359) (-2.55000,0.000432) (-2.50000,0.000518) (-2.45000,0.000619) (-2.40000,0.000739)
    (-2.35000,0.000881) (-2.30000,0.001047) (-2.25000,0.001242) (-2.20000,0.001471) (-2.15000,0.001738)
    (-2.10000,0.002049) (-2.05000,0.002411) (-2.00000,0.002832) (-1.95000,0.003318) (-1.90000,0.003881)
    (-1.85000,0.004530) (-1.80000,0.005277) (-1.75000,0.006135) (-1.70000,0.007118) (-1.65000,0.008242)
    (-1.60000,0.009526) (-1.55000,0.010988) (-1.50000,0.012651) (-1.45000,0.014537) (-1.40000,0.016672)
    (-1.35000,0.019085) (-1.30000,0.021807) (-1.25000,0.024871) (-1.20000,0.028313) (-1.15000,0.032172)
    (-1.10000,0.036492) (-1.05000,0.041317) (-1.00000,0.046697) (-0.95000,0.052686) (-0.90000,0.059338)
    (-0.85000,0.066716) (-0.80000,0.074883) (-0.75000,0.083908) (-0.70000,0.093864) (-0.65000,0.104828)
    (-0.60000,0.116882) (-0.55000,0.130112) (-0.50000,0.144610) (-0.45000,0.160471) (-0.40000,0.177797)
    (-0.35000,0.196693) (-0.30000,0.217271) (-0.25000,0.239646) (-0.20000,0.263939) (-0.15000,0.290279)
    (-0.10000,0.318797) (-0.05000,0.349631) (-0.00000,0.382925) (0.05000,0.367557) (0.10000,0.352325)
    (0.15000,0.337256) (0.20000,0.322376) (0.25000,0.307711) (0.30000,0.293285) (0.35000,0.279121)
    (0.40000,0.265242) (0.45000,0.251669) (0.50000,0.238422) (0.55000,0.225517) (0.60000,0.212972)
    (0.65000,0.200802) (0.70000,0.189018) (0.75000,0.177633) (0.80000,0.166655) (0.85000,0.156092)
    (0.90000,0.145949) (0.95000,0.136230) (1.00000,0.126937) (1.05000,0.118070) (1.10000,0.109627)
    (1.15000,0.101606) (1.20000,0.094001) (1.25000,0.086807) (1.30000,0.080016) (1.35000,0.073620)
    (1.40000,0.067609) (1.45000,0.061971) (1.50000,0.056696) (1.55000,0.051771) (1.60000,0.047183)
    (1.65000,0.042918) (1.70000,0.038963) (1.75000,0.035303) (1.80000,0.031923) (1.85000,0.028810)
    (1.90000,0.025949) (1.95000,0.023325) (2.00000,0.020924) (2.05000,0.018732) (2.10000,0.016735)
    (2.15000,0.014921) (2.20000,0.013276) (2.25000,0.011788) (2.30000,0.010445) (2.35000,0.009236)
    (2.40000,0.008149) (2.45000,0.007176) (2.50000,0.006305) (2.55000,0.005528) (2.60000,0.004837)
    (2.65000,0.004223) (2.70000,0.003679) (2.75000,0.003198) (2.80000,0.002774) (2.85000,0.002401)
    (2.90000,0.002074) (2.95000,0.001788) (3.00000,0.001537) (3.05000,0.001319) (3.10000,0.001129)
    (3.15000,0.000965) (3.20000,0.000822) (3.25000,0.000699) (3.30000,0.000594) (3.35000,0.000503)
    (3.40000,0.000425) (3.45000,0.000358) (3.50000,0.000301) (3.55000,0.000253) (3.60000,0.000212)} -- (3.6,0)--(-3.6,0)--cycle;
 \draw[plane,line width=1pt] plot coordinates {
    (-3.60000,0.000006) (-3.55000,0.000007) (-3.50000,0.000009) (-3.45000,0.000011) (-3.40000,0.000014)
    (-3.35000,0.000018) (-3.30000,0.000022) (-3.25000,0.000027) (-3.20000,0.000034) (-3.15000,0.000041)
    (-3.10000,0.000051) (-3.05000,0.000062) (-3.00000,0.000077) (-2.95000,0.000094) (-2.90000,0.000114)
    (-2.85000,0.000139) (-2.80000,0.000169) (-2.75000,0.000204) (-2.70000,0.000247) (-2.65000,0.000298)
    (-2.60000,0.000359) (-2.55000,0.000432) (-2.50000,0.000518) (-2.45000,0.000619) (-2.40000,0.000739)
    (-2.35000,0.000881) (-2.30000,0.001047) (-2.25000,0.001242) (-2.20000,0.001471) (-2.15000,0.001738)
    (-2.10000,0.002049) (-2.05000,0.002411) (-2.00000,0.002832) (-1.95000,0.003318) (-1.90000,0.003881)
    (-1.85000,0.004530) (-1.80000,0.005277) (-1.75000,0.006135) (-1.70000,0.007118) (-1.65000,0.008242)
    (-1.60000,0.009526) (-1.55000,0.010988) (-1.50000,0.012651) (-1.45000,0.014537) (-1.40000,0.016672)
    (-1.35000,0.019085) (-1.30000,0.021807) (-1.25000,0.024871) (-1.20000,0.028313) (-1.15000,0.032172)
    (-1.10000,0.036492) (-1.05000,0.041317) (-1.00000,0.046697) (-0.95000,0.052686) (-0.90000,0.059338)
    (-0.85000,0.066716) (-0.80000,0.074883) (-0.75000,0.083908) (-0.70000,0.093864) (-0.65000,0.104828)
    (-0.60000,0.116882) (-0.55000,0.130112) (-0.50000,0.144610) (-0.45000,0.160471) (-0.40000,0.177797)
    (-0.35000,0.196693) (-0.30000,0.217271) (-0.25000,0.239646) (-0.20000,0.263939) (-0.15000,0.290279)
    (-0.10000,0.318797) (-0.05000,0.349631) (-0.00000,0.382925) (0.05000,0.367557) (0.10000,0.352325)
    (0.15000,0.337256) (0.20000,0.322376) (0.25000,0.307711) (0.30000,0.293285) (0.35000,0.279121)
    (0.40000,0.265242) (0.45000,0.251669) (0.50000,0.238422) (0.55000,0.225517) (0.60000,0.212972)
    (0.65000,0.200802) (0.70000,0.189018) (0.75000,0.177633) (0.80000,0.166655) (0.85000,0.156092)
    (0.90000,0.145949) (0.95000,0.136230) (1.00000,0.126937) (1.05000,0.118070) (1.10000,0.109627)
    (1.15000,0.101606) (1.20000,0.094001) (1.25000,0.086807) (1.30000,0.080016) (1.35000,0.073620)
    (1.40000,0.067609) (1.45000,0.061971) (1.50000,0.056696) (1.55000,0.051771) (1.60000,0.047183)
    (1.65000,0.042918) (1.70000,0.038963) (1.75000,0.035303) (1.80000,0.031923) (1.85000,0.028810)
    (1.90000,0.025949) (1.95000,0.023325) (2.00000,0.020924) (2.05000,0.018732) (2.10000,0.016735)
    (2.15000,0.014921) (2.20000,0.013276) (2.25000,0.011788) (2.30000,0.010445) (2.35000,0.009236)
    (2.40000,0.008149) (2.45000,0.007176) (2.50000,0.006305) (2.55000,0.005528) (2.60000,0.004837)
    (2.65000,0.004223) (2.70000,0.003679) (2.75000,0.003198) (2.80000,0.002774) (2.85000,0.002401)
    (2.90000,0.002074) (2.95000,0.001788) (3.00000,0.001537) (3.05000,0.001319) (3.10000,0.001129)
    (3.15000,0.000965) (3.20000,0.000822) (3.25000,0.000699) (3.30000,0.000594) (3.35000,0.000503)
    (3.40000,0.000425) (3.45000,0.000358) (3.50000,0.000301) (3.55000,0.000253) (3.60000,0.000212)};
 \draw[->,black!70] (-3.68,0)--(3.82,0);
 \node[below] at (3.39,0) {$t=\log k$};
 \foreach \x in {-2,0,2}{\draw (\x,0)--(\x,-.009) node[below] {$\x$};}
 \draw[heightline,densely dashed] (0,0)--(0,.382925)--(-1.0,.382925) node[left] {$A$};
 \fill[heightline] (0,.382925) circle(1.5pt);
 \node (area) at (1.94,.300) {area $=\tfrac12$};
 \draw[->,thin] (area.south west)--(.56,.126);
 \node[plane] at (-1.98,.157) {$E(t)$};
\end{scope}
\end{tikzpicture}
\caption{Two areas for unit forward and total volatility $\Delta=1$.
At left the densities cross at $1/2$. The shaded area
$A=\int_{1/2}^\infty(\phi(z-1)-\phi(z))\,\mathrm dz=2\Phi(1/2)-1$
is the undiscounted at-the-money call price. At right
$E(t)=u(1,1,e^t)-\max(1,e^t)$ is the excess at log strike $t$.
Its peak is $E(0)=A$ and its integral over $\R$ is $1/2$.
The two areas are the total variation distance and the relative
entropy, respectively, between $N(1,1)$ and $N(0,1)$.
Both plots omit the far tails.}
\label{fig:areas}
\end{figure}

At unit forward price the excess of the undiscounted call price
over its intrinsic value $(1-k)_+$ is $u(s,1,k)-\max(1,k)$.
Since $u(v,1,k)=\E\max(L_{\sqrt v},k)$, differentiating twice
in $k$ gives the density $f_v(k)$ of $L_{\sqrt v}$ for $v>0$.
Thus $\partial_v u(v,1,k)=k^2 f_v(k)/2$ by~\eqref{eq:hr-bspair}.
Integrating in $v$ and using continuity at zero, Tonelli's theorem
and $\E L_{\sqrt v}=1$, we obtain
\begin{equation}\label{eq:hr-log-strike}
  \int_0^\infty\bigl(u(s,1,k)-\max(1,k)\bigr)\,\frac{\dd k}{k}
  =\frac12\int_0^s \int_0^\infty k f_v(k)\,\dd k\,\dd v
  =\frac{s}{2}.
\end{equation}
Figure~\ref{fig:areas} relates this area to the price of a single
call. Section~\ref{sec:beyond} identifies it as a relative entropy
for an arbitrary bivariate margin.

\paragraph{The multivariate equation.}
The multivariate Black--Scholes equation involves the covariance
matrix of the underlying Gaussian vector. For a payoff homogeneous
of degree one, the equation can be expressed entirely in terms of
the variogram. 

\Needspace{10\baselineskip}
\begin{proposition}\label{prop:hr-pde}
  For $U(t,x)=\ell_{t\Gamma}(x)$ we have
  \begin{equation}\label{eq:hr-pde}
    \partial_t U=-\frac12\sum_{i<j}\Gamma_{ij}x_i x_j
    \partial_{x_i x_j}U,\qquad U(0,x)=\max_{i\in D}x_i .
  \end{equation}
  On $t>0$, $x\in(0,\infty)^d$, the equation holds in the
  distributional sense, and classically if $\Gamma$ has affine
  rank $d-1$. At every such full-rank variogram,
  \begin{equation}\label{eq:hr-parameter}
    \frac{\partial\ell_\Gamma(x)}{\partial\Gamma_{ij}}
    =-\tfrac12 x_i x_j\,\partial_{x_i x_j}\ell_\Gamma(x),
    \qquad i<j,
  \end{equation}
  where $\Gamma_{ij}$ and $\Gamma_{ji}$ vary together.
\end{proposition}

\begin{proof}
  At full affine rank, write $\Gamma_{ij}=\|v_i-v_j\|^2$ for
  affinely independent $v_i\in\R^{d-1}$. The Gram matrix $\Sigma$
  of the linearly independent vectors $(v_i,1)$ is positive
  definite and has variogram $\Gamma$. For any symmetric $H$ with
  zero diagonal and sufficiently small $|h|$, the matrix
  $\Sigma_h=\Sigma-hH/2$ remains positive definite, with unchanged
  diagonal and variogram $\Gamma+hH$.

  Let $p_h$ be the density of $N_d(0,\Sigma_h)$ and put
  $a=\tfrac12\operatorname{diag}\Sigma$. For $x=e^y$ componentwise,
  a change of variables in~\eqref{eq:spectral} defines a function
  \begin{displaymath}
    V(h,x)=\ell_{\Gamma+hH}(x)
    =\int_{\R^d}\max_i e^{z_i}\,p_h(z-y+a)\dd z .
  \end{displaymath}
  Gaussian decay of the density and its derivatives, locally
  uniform in $(h,y)$, permits differentiation under the integral.
  Since $\partial_h\widehat p_h(\xi)
  =\tfrac14(\xi^\top H\xi)\widehat p_h(\xi)$, Fourier inversion gives
  $\partial_h p_h=-\tfrac14\sum_{i,j}H_{ij}\partial_{ij}p_h$.
  The two derivatives of the shifted density can be taken in $y$.
  For $i\ne j$, $\partial_{y_i y_j}[V(h,e^y)]
  =x_ix_j\partial_{x_i x_j}V(h,x)$, so symmetry gives
  \begin{equation}\label{eq:variogram-direction}
    \partial_h V(h,x)
    =-\tfrac12\sum_{i<j}H_{ij}x_ix_j
      \partial_{x_i x_j}V(h,x).
  \end{equation}
  At $h=0$, taking $H_{ij}=H_{ji}=1$ and all other entries zero
  yields~\eqref{eq:hr-parameter}. Starting from $t\Gamma$, $t>0$,
  and taking $H=\Gamma$ gives~\eqref{eq:hr-pde}.
  At $t=0$ all spectral factors equal one.

  For arbitrary $\Gamma$, let $G$ be a centered Gaussian vector
  with this variogram and let $Z\sim N_d(0,I_d)$ be independent
  of $G$. For $\varepsilon>0$, $G+\sqrt{\varepsilon/2}\,Z$ has
  positive definite covariance. Its variogram $\Gamma^\varepsilon$
  has full affine rank, with $\Gamma^\varepsilon_{ij}
  =\Gamma_{ij}+\varepsilon$ for $i\ne j$.
  In $U^\varepsilon(t,x)=\ell_{t\Gamma^\varepsilon}(x)$ the
  original spectral factors are multiplied by
  $L_i=\exp\{\sqrt{t\varepsilon/2}\,Z_i-t\varepsilon/4\}$.
  Bounding the difference of maxima by the sum of absolute
  differences and using independence and the unit means gives
  \begin{displaymath}
    |U^\varepsilon(t,x)-U(t,x)|
    \le\sum_i x_i\E|L_i-1|
    \le\Bigl(\sum_i x_i\Bigr)\sqrt{e^{t\varepsilon/2}-1}
  \end{displaymath}
  by Cauchy--Schwarz. Thus $U^\varepsilon\to U$ locally uniformly.
  Testing~\eqref{eq:hr-pde} for $U^\varepsilon$ against smooth
  functions compactly supported in $(0,\infty)\times(0,\infty)^d$
  and integrating by parts, we may pass to the limit since
  $\Gamma^\varepsilon\to\Gamma$ entrywise.
\end{proof}

Let $Y^{(t)}$ be a H\"usler--Reiss random vector with
variogram $t\Gamma$ and unit Fr\'echet margins. Then the
componentwise logarithm of $Y^{(t)}$ has standard Gumbel
margins and distribution function
\begin{displaymath}
  F_t(y)=\Pp\{\log Y_j^{(t)}\le y_j,\ j\in D\}
  =\exp\{-U(t,e^{-y_1},\ldots,e^{-y_d})\},
  \qquad y\in\R^d.
\end{displaymath}
In these coordinates the factors $x_ix_j$ in~\eqref{eq:hr-pde}
disappear. At full affine rank the chain rule gives, for $i\ne j$,
$\partial_{y_i y_j}\log F_t=-x_i x_j\partial_{x_i x_j}U$
at $x_k=e^{-y_k}$, $k\in D$. Thus
\begin{displaymath}
  \partial_t\log F_t=-\frac12\sum_{i<j}\Gamma_{ij}
  \partial_{y_i y_j}\log F_t,\qquad
  \log F_0(y)=-\max_i e^{-y_i}.
\end{displaymath}
For $t>0$ the equation holds classically at full affine rank and
in the distributional sense for every finite variogram. Indeed,
the functions $-U^\varepsilon(t,e^{-y})$ from the proof of
Proposition~\ref{prop:hr-pde} converge locally uniformly to
$\log F_t(y)$, so the transformed equation passes to the limit
against smooth compactly supported test functions.

\paragraph{A comparison bound from pairwise extremal coefficients.}
For $i<j$ put $\ell^\Gamma_{ij}(a,b)=\ell_\Gamma(ae_i+be_j)$ and
$\theta^\Gamma_{ij}=\ell^\Gamma_{ij}(1,1)$. The next bound gives
a quantitative version of the pointwise ordering implied by
\citet[Theorem~4.7]{CorradiniStrokorb2024}. The two variograms
need not be comparable.

\begin{corollary}\label{cor:hr-pair-bound}
  For any two finite variograms $\Gamma,\widetilde\Gamma$ and
  $x\in[0,\infty)^d$,
  \begin{equation}\label{eq:hr-pair-bound}
    \bigl(\ell_{\widetilde\Gamma}(x)-\ell_\Gamma(x)\bigr)_+
    \le \sum_{i<j}\bigl(\ell^{\widetilde\Gamma}_{ij}(x_i,x_j)
    -\ell^\Gamma_{ij}(x_i,x_j)\bigr)_+
    \le \sum_{i<j}\sqrt{x_i x_j}\,
       \bigl(\theta^{\widetilde\Gamma}_{ij}-\theta^\Gamma_{ij}\bigr)_+ .
  \end{equation}
  Both bounds have optimal constant one, even for fixed $x>0$
  and full-rank variograms.
\end{corollary}
\begin{proof}
  Suppose first that both variograms have full affine rank and
  $x>0$. Under $P_i$ let $Y_k=\log(\eta_k/\eta_i)$ and put
  $c_k=\log(x_i/x_k)$ for $k\ne i$. The joint law of the $Y_k$
  has a nonsingular Gaussian density. By~\eqref{eq:sites},
  $\partial_i\ell_\Gamma(x)=P_i\{Y_k\le c_k,\ k\ne i\}$.
  Varying $x_j$ moves only the threshold $c_j$. With $f_j$ the
  density of $Y_j$ under $P_i$, differentiation gives
  \[
     -x_j\partial_{x_i x_j}\ell_\Gamma(x)=f_j(c_j)\,p_{ij},
     \qquad
     p_{ij}=P_i\{Y_k\le c_k,\ k\ne i,j\mid Y_j=c_j\},
  \]
  where the conditional law is given by Gaussian regression.
  For the bivariate margin the same calculation gives $f_j(c_j)$
  alone. By~\eqref{eq:hr-parameter},
  \begin{equation}\label{eq:active-tie}
    \partial_{\Gamma_{ij}}\ell_\Gamma(x)
      =p_{ij}\,\partial_{\Gamma_{ij}}\ell^\Gamma_{ij}(x_i,x_j)
      =p_{ij}\,\frac{x_i f_j(c_j)}{2}.
  \end{equation}
  Thus the fraction of the pairwise derivative that survives is the
  conditional probability that the tied pair is maximal.
  It is one for $d=2$ and strictly between
  zero and one for $d\ge3$.

  Put $H=\widetilde\Gamma-\Gamma$ and
  $\Gamma(r)=\Gamma+rH$, $0\le r\le1$. The matrices in~\eqref{eq:gram}
  remain positive definite along this segment. By the chain rule,
  \[
    \frac{\mathrm d}{\mathrm d r}\ell_{\Gamma(r)}(x)
    =\sum_{i<j} H_{ij}(\partial_{\Gamma_{ij}}\ell)_{\Gamma(r)}(x)
    \le\sum_{i<j,\; H_{ij}>0}
    \frac{\mathrm d}{\mathrm d r}\ell^{\Gamma(r)}_{ij}(x_i,x_j).
  \]
  Indeed, each term with $H_{ij}\le0$ is nonpositive, and the
  bivariate function depends on the variogram only through its
  $ij$ entry. Integrating from zero to one therefore sums exactly
  the positive increases of the bivariate functions on the right.
  This proves the first bound.

  For $a,b,\Delta>0$, rewriting~\eqref{eq:vega} gives
  \begin{displaymath}
    \frac{\partial}{\partial\Delta}\B_{\Delta/2}(a,b)
    =\sqrt{ab}\exp\left\{-\frac{\log^2(a/b)}{2\Delta^2}\right\}
    \phi(\Delta/2)
    \le\sqrt{ab}\,\frac{\partial}{\partial\Delta}\B_{\Delta/2}(1,1).
  \end{displaymath}
  Integrating between the two values of $\Delta$ gives the second
  bound. The approximation by full-rank variograms in the proof of
  Proposition~\ref{prop:hr-pde} and continuity in $x$ extend both
  bounds to arbitrary finite variograms and nonnegative $x$.

  To see sharpness for fixed $x>0$, let $\Gamma(s)$ have all
  off-diagonal entries equal to $s>0$. Conditional on $Y_j=c_j$,
  each remaining $Y_k$ is normal with mean $c_j/2-s/4$ and
  variance $3s/4$, by~\eqref{eq:gram}. Thus $p_{ij}\to1$ as
  $s\to\infty$ for every pair. The exponential factor in the
  bivariate derivative above also tends to one. Comparing
  $\Gamma(s)$ with $\Gamma(s+1)$ and integrating the derivatives
  over $[s,s+1]$ gives, with $\theta_s=2\Phi(\sqrt{s}/2)$,
  \[
    \lim_{s\to\infty}
    \frac{\ell_{\Gamma(s+1)}(x)-\ell_{\Gamma(s)}(x)}
    {\theta_{s+1}-\theta_s}
    =\sum_{i<j}\sqrt{x_ix_j}.
  \]
  Indeed, by~\eqref{eq:active-tie}, writing $p_{ij}(s)$ for the
  conditional probability at $\Gamma(s)$, we have
  \[
    \frac{\mathrm d\ell_{\Gamma(s)}(x)/\mathrm ds}{\theta_s'}
    =\sum_{i<j}\sqrt{x_i x_j}\,
      \exp\left\{-\frac{\log^2(x_i/x_j)}{2s}\right\}p_{ij}(s).
  \]
  The ratio of increments is the average of this derivative ratio
  over $u\in[s,s+1]$ with weights proportional to $\theta_u'>0$.
  The derivative ratio converges uniformly on these intervals,
  proving sharpness of both bounds.
\end{proof}


In particular, write $\theta^\Gamma(A)=\ell_\Gamma(\one_A)$.
Taking $x=\one_A$ in~\eqref{eq:hr-pair-bound} and interchanging
the two variograms gives
\begin{displaymath}
  \bigl|\theta^{\widetilde\Gamma}(A)-\theta^\Gamma(A)\bigr|
  \le \sum_{i<j,\; i,j\in A}
  \bigl|\theta^{\widetilde\Gamma}_{ij}-\theta^\Gamma_{ij}\bigr|.
\end{displaymath}
For $|A|=m\ge2$, the best constant multiplying the largest
absolute pairwise error on $A$ is therefore $\binom{m}{2}$.
Sharpness follows by applying the last part of the proof to the
$m$-dimensional margin with all weights equal to one.

\section{Which margins determine the joint law?}
\label{sec:beyond}

Corollary~\ref{cor:hr-pair-bound} compares two H\"usler--Reiss
laws. We now fix one H\"usler--Reiss law and ask which of its
margins determine it among all simple max-stable laws, that is,
all max-stable laws with unit Fr\'echet margins.

The corresponding question for option prices is whether agreement
with Black--Scholes prices for some payoffs forces agreement for
all European payoffs at the same maturity. We first give the
identification criterion in terms of margins. We then show how
to replace some of these margins by integrals of option prices
and apply the criterion to normalized asset prices.

\subsection{Identification from marginal distributions}

For $A\subseteq D=\{1,\ldots,d\}$, we call the restriction of
$\ell$ to vectors $x$ with $x_j=0$ for $j\notin A$ the
\emph{$A$-margin}. It specifies the corresponding marginal
distribution. For consistency inequalities
relating exponent measures of different orders, see
\citet{PapastathopoulosTawn2014}.

\begin{theorem}
  \label{thm:rank}
  Let $\ell_\Gamma$ have finite variogram and affine
  rank $q\ge1$. Choose $v_i\in\R^q$ with
  $\Gamma_{ij}=\|v_i-v_j\|^2$. The following statements hold.
  \begin{enumerate}
  \item Let $B\subseteq D$ be a set of $q+1$ indices such that the
    points $v_j$, $j\in B$, are affinely independent.  If a stable
    tail dependence function $\ell$ agrees with $\ell_\Gamma$ on the
    $B$-margin and on all bivariate margins corresponding to pairs
    $(i,j)$ with $i\notin B$ and $j\in B$, then $\ell=\ell_\Gamma$.
  \item For every finite set $E\subset[0,\infty)^d$ there are
    infinitely many distinct stable tail dependence functions $\ell$
    that agree with $\ell_\Gamma$ on $E$ and on every $A$-margin for
    which the points $v_i$, $i\in A$, lie in a proper affine
    subspace of $\R^q$.
  \end{enumerate}
  Consequently, the smallest $k$ for which all margins of order $k$
  determine $\ell_\Gamma$ is $q+1$, even when all extremal coefficients
  are given.
\end{theorem}

The geometric idea behind part~1 is simple. A point in
$\R^q$ is uniquely determined by its distances to $q+1$
affinely independent points. Thus, once the configuration
of the points indexed by $B$ is fixed, the distances
$\sqrt{\Gamma_{ij}}$, $i\notin B$, $j\in B$, uniquely
determine the positions of all remaining points.

For $q\ge2$, the collection of margins specified in
part~2 is maximal in the following sense. Prescribing
even one additional margin whose sites span $\R^q$
affinely restores uniqueness by part~1, since all
bivariate margins are already prescribed. In contrast,
prescribing any finite number of additional values of
the stable tail dependence function cannot restore
uniqueness.

The difficulty is that a competing max-stable law need not admit a
Gaussian representation. We show that agreement on the $B$-margin
allows us to recover a standard Gaussian vector from the spectral
ratios of the competing law.  Agreement on the prescribed bivariate
margins then forces all remaining spectral ratios to be lognormal
functions of this same Gaussian
vector. Proposition~\ref{prop:projection} shows why a single relative
entropy associated with each of these bivariate margins suffices.
Conversely, if the points of a margin lie in a proper affine
subspace, a translation perpendicular to it leaves their spectral
ratios unchanged. This is the key to part~2.

The case $q=0$ is exceptional. All points $v_i$ then coincide, and the
corresponding H\"usler--Reiss law exhibits complete dependence. Part~1
remains valid with $B=\{b\}$, since agreement of the prescribed
bivariate margins implies $\E_Q|\eta_i-\eta_b|=2\ell_{ib}(1,1)-2=0$
for $i\ne b$.  Hence all spectral factors coincide almost surely and
$\ell(x)=\max_i x_i$. In fact, the single extremal coefficient
$\theta(D)=1$ already forces complete dependence.

\begin{example}
  The case $q=1$ is particularly noteworthy. All sites then lie on a
  line, with at least two distinct sites, say $v_1\ne v_2$. Taking
  $B=\{1,2\}$ in part~1 shows that the bivariate margins alone
  determine the joint law among all simple max-stable laws,
  irrespective of the dimension $d$. In particular, the $2d-3$
  bivariate margins corresponding to $\{1,2\}$ and to $\{1,i\}$
  and $\{2,i\}$ for $i=3,\ldots,d$ suffice.
  Each bivariate margin with indices $i,j$ specifies
  $\ell(e_i+te_j)$ for every $t>0$. By part~2 with $E=\{0,1\}^d$,
  even the complete collection of extremal coefficients leaves
  infinitely many possible joint laws.
\end{example}

\subsection{Option prices and relative entropy}

In~\eqref{eq:hr-log-strike} we integrated the excess of a
Black--Scholes call price over intrinsic value with respect to
log strike. To interpret the same integral for an arbitrary
spectral representation~\eqref{eq:spectral} under $Q$, observe
that $\E_Q\eta_i=\E_Q\eta_j=1$ implies
\begin{displaymath}
  \ell_{ij}(1,k)-\max(1,k)
  =\E_Q(\eta_i-k\eta_j)_+-(1-k)_+,\qquad k>0.
\end{displaymath}
When the factors are terminal asset prices normalized by their
forward prices, the right-hand side is the excess of the
undiscounted exchange option price over its intrinsic value.
If $\eta_j=1$, the payoff is that of an ordinary call.

To evaluate the integral of this excess over log strike, put
$\dd P_i=\eta_i\,\dd Q$. For probability measures $P$ and $P'$, the
\emph{relative entropy} is defined by
$D_{\rm KL}(P\Vert P')=\E_P\log(\dd P/\dd P')$ if $P\ll P'$ and 
$D_{\rm KL}(P\Vert P')=\infty$ otherwise.

To compute $D_{\rm KL}(P_i\Vert P_j)$, use
$\E_Q\eta_i=\E_Q\eta_j=1$ to write
\begin{displaymath}
  \ell_{ij}(1,k)-\max(1,k)
  =\begin{cases}
    \E_Q(k\eta_j-\eta_i)_+,&0<k<1,\\
    \E_Q(\eta_i-k\eta_j)_+,&k\ge1.
  \end{cases}
\end{displaymath}
For any $u,v>0$, direct integration yields
\begin{align*}
  \int_0^1(kv-u)_+\,\frac{\dd k}{k}
  +\int_1^\infty(u-kv)_+\,\frac{\dd k}{k}
  =u\log(u/v)-u+v.
\end{align*}
The identity extends to $u,v\ge0$ by taking the right-hand
side to be $v$ if $u=0$ and infinity if $u>0$ and $v=0$.
Substituting $u=\eta_i$ and $v=\eta_j$ and applying
Tonelli's theorem gives
\begin{equation}\label{eq:entropy}
  I_{ij}=\int_0^\infty
  \bigl(\ell_{ij}(1,k)-\max(1,k)\bigr)\,\frac{\dd k}{k}
  =D_{\rm KL}(P_i\Vert P_j).
\end{equation}
Indeed, if $P_i\{\eta_j=0\}>0$, both sides of~\eqref{eq:entropy}
are infinite. Otherwise $P_i\ll P_j$ and $\eta_i/\eta_j$ is a
version of $\dd P_i/\dd P_j$ on $\{\eta_j>0\}$. The negative part
of $\eta_i\log(\eta_i/\eta_j)$ is bounded by $\eta_j/e$, and the
terms $-\eta_i+\eta_j$ cancel in expectation.
The order of the indices matters, since $I_{ij}$ and $I_{ji}$ can
differ.
This is a special case of integral representations of divergences, see
\citep{ReidWilliamson2011,Sason2018}.

For a H\"usler--Reiss pair, substituting $s=\Gamma_{ij}$
in~\eqref{eq:hr-log-strike} and using~\eqref{eq:call-exponent}
gives, at unit forward price,
\begin{equation}\label{eq:varianceprice}
  I_{ij}=\int_0^\infty
  \bigl(e^{rT}C_0(1,k)-(1-k)_+\bigr)\,\frac{\dd k}{k}
  =\frac{\Gamma_{ij}}2=\frac{\sigma^2T}{2},
  \qquad \sigma\sqrt T=\sqrt{\Gamma_{ij}} .
\end{equation}
In particular, if a bivariate margin of an arbitrary simple max-stable
law coincides with the corresponding H\"usler--Reiss margin, then
$D_{\rm KL}(P_i\Vert P_j)=\tfrac12\Gamma_{ij}$.  In the next
subsection we show that, for the pairs linking the remaining sites to
those indexed by $B$, this equality alone suffices for identification
in part~1 of Theorem~\ref{thm:rank}.

\subsection{Projection and identification}
\label{sec:proj-ident}

We first show that the $A$-margin of $\ell$ determines the joint
distribution of certain ratios of components of
$\eta=(\eta_1,\dots,\eta_d)$. Fix $b\in A\subseteq D$ and introduce
the probability measure $\dd P_b=\eta_b\,\dd Q$. Since $\eta_b>0$
$P_b$-almost surely, the ratios $R_i=\eta_i/\eta_b$, $i\in A$, are
well defined under $P_b$.

The key observation is that increasing $x_b$ while keeping all other
weights fixed changes the maximum $\max_i x_i\eta_i$ at rate $\eta_b$
if the $b$th coordinate attains the maximum and at rate zero
otherwise.  
For arbitrary $s_i>0$, $i\in A\setminus\{b\}$, put
$x_b=1$, $x_i=1/s_i$ for $i\in A\setminus\{b\}$, and
$x_i=0$ for $i\notin A$. Taking the right partial derivative
with respect to $x_b$ yields
\begin{equation}\label{eq:ratio}
  \partial_b^+\ell(x)
  =\E_Q\bigl[\eta_b\one_{\{\eta_b\ge
    \max_{i\in A\setminus\{b\}}\eta_i/s_i\}}\bigr]
  =P_b\{R_i\le s_i\text{ for all }i\in A\setminus\{b\}\}.
\end{equation}
Here $\max\varnothing=0$ if $A=\{b\}$. The difference quotients
are bounded by $\eta_b$, which justifies differentiation under
the expectation. Letting positive thresholds decrease to zero
also recovers any mass on the coordinate faces.
Thus the $A$-margin of $\ell$ determines the joint distribution of
$(R_i)_{i\in A}$ under $P_b$.  For related inversion formulas see
\citet{FalkStupfler2017,FalkStupfler2019}.

Fix a reference H\"usler--Reiss law with finite variogram
$\Gamma$ and stable tail dependence function
$\ell_\Gamma$. Choose points $v_i$ in a Euclidean
space such that $\Gamma_{ij}=\|v_i-v_j\|^2$, $i,j\in D$.
All geometric quantities introduced below refer exclusively
to this reference law.

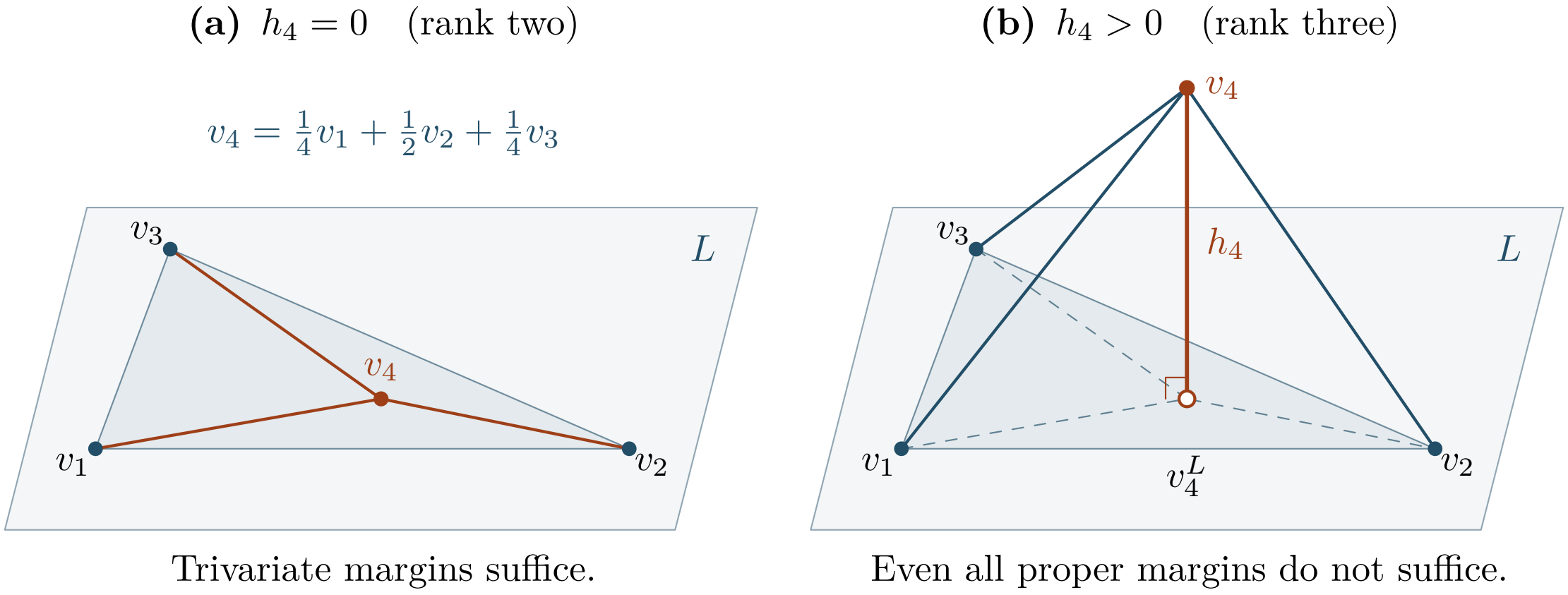
\begin{figure}[htbp]
\centering
\begin{tikzpicture}[x=1cm,y=1cm,font=\small,line cap=round,line join=round]
\foreach \n/\shift in {0/0,1/7.55}{
\begin{scope}[shift={(\shift,0)}]
 \coordinate (a) at (0,-.28);
 \coordinate (b) at (5,-.28);
 \coordinate (c) at (.70,1.59);
 \coordinate (p) at (2.675,.1875);
 \coordinate (v) at (2.675,3.10);
 \filldraw[fill=plane!5,draw=plane!50,thin]
   (-.85,-1.04)--(5.43,-1.04)--(6.20,1.98)--(-.08,1.98)--cycle;
 \node[plane] at (5.69,1.6) {$L$};
 \filldraw[plane!65,fill=plane!12] (a)--(b)--(c)--cycle;
 \ifnum\n=0
  \node at (2.7,3.69) {\textbf{(a)}\enspace $h_4=0$\quad (rank two)};
  \node[plane] at (2.7,2.68) {$v_4=\tfrac14v_1+\tfrac12v_2+\tfrac14v_3$};
  \draw[heightline,thick] (a)--(p)--(b) (p)--(c);
  \fill[heightline] (p) circle(2pt) node[above=1pt] {$v_4$};
  \node at (2.7,-1.43) {Trivariate margins suffice.};
 \else
  \node at (2.7,3.69) {\textbf{(b)}\enspace $h_4>0$\quad (rank three)};
  \draw[plane!72,dashed] (a)--(p)--(b) (p)--(c);
  \draw[plane,thick] (a)--(v)--(b) (c)--(v);
  \draw[heightline,line width=1.1pt] (v)--node[right=1pt] {$h_4$} (p);
  \draw[heightline,thin] (2.475,.1875)--(2.475,.3875)--(2.675,.3875);
  \fill[heightline] (v) circle(2.1pt) node[right=1pt] {$v_4$};
  \filldraw[fill=white,draw=heightline,thick] (p) circle(2.1pt)
    node[below=11pt,text=black] {$v_4^L$};
  \node at (2.7,-1.43) {Even all proper margins do not suffice.};
 \fi
 \foreach \pt/\pos/\idx in {a/below left/1,b/below right/2,c/above left/3}
   \fill[plane] (\pt) circle(1.95pt) node[\pos,text=black,inner sep=1.2pt] {$v_{\idx}$};
\end{scope}}
\end{tikzpicture}
\caption{The same three noncollinear sites span $L$ in both panels.
The fourth site on the right projects onto its position on the left.
At height zero the three distances to the anchors fix its position
in $L$. Any positive height changes the identification threshold
from three to four, although the error bound in~\eqref{eq:stability}
tends to zero with the height.}
\label{fig:projection}
\end{figure}

Let $\ell$ be the stable tail dependence function of an arbitrary
simple max-stable law, and let $I_{ij}$ be the relative entropies
obtained from its bivariate margins by~\eqref{eq:entropy}. We impose
no Gaussian assumptions on this competing law.  Let $B\subseteq D$
consist of $m+1$ indices for which the points $v_j$, $j\in B$, are
affinely independent.  Denote their affine span by $L$.  For each
$i\in D$, let $v_i^L$ be the orthogonal projection of $v_i$ onto $L$
and put $h_i=\|v_i-v_i^L\|$.  Write $\ell_L$ for the H\"usler--Reiss
stable tail dependence function associated with the variogram
$\Gamma^L_{ij}=\|v_i^L-v_j^L\|^2$.  For $j\in B$, Pythagoras gives
$\Gamma_{ij}=\|v_i^L-v_j\|^2+h_i^2$. Subtracting the equations for two
different $j$ eliminates $h_i^2$. The resulting linear equations
determine $v_i^L$ in $L$, and any one of the original equations then
gives $h_i$. Figure~\ref{fig:projection} illustrates this when $L$ is
a plane. We call the sites indexed by $B$ the \emph{anchors}.  Since
$v_i^L$, $i\notin B$, belongs to the affine span of the affinely
independent points $v_j$, $j\in B$, it admits a unique representation
as their affine combination,
\begin{equation}\label{eq:affine-coordinates}
  v_i^L=\sum_{j\in B}\beta_{ij}v_j,\qquad
  \sum_{j\in B}\beta_{ij}=1.
\end{equation}
The coefficients $\beta_{ij}$, called the affine coordinates of
$v_i^L$, are all nonnegative if and only if $v_i^L$ belongs to the
convex hull of the points $v_j$, $j\in B$.

The following proposition bounds the difference between
$\ell$ and the projected H\"usler--Reiss function $\ell_L$
in terms of the geometry of the reference model and the
discrepancies $I_{ij}-\Gamma_{ij}/2$, provided that the
two original laws agree on the $B$-margin.

\Needspace{14\baselineskip}
\begin{proposition}\label{prop:projection}
  Suppose $\ell$ agrees with $\ell_\Gamma$ on the $B$-margin
  and $I_{ij}<\infty$ for $i\notin B$, $j\in B$.
  Define
  \[
    \rho_i=\tfrac12 h_i^2+
    \sum_{j\in B}\beta_{ij}\bigl(I_{ij}-\tfrac12\Gamma_{ij}\bigr).
  \]
  Then $\rho_i\ge0$ for all $i\notin B$ and, for every
  $x=(x_1,\ldots,x_d)\in[0,\infty)^d$,
  \begin{equation}\label{eq:stability-rho}
    |\ell(x)-\ell_L(x)|
    \le\sum_{i\notin B}x_i\sqrt{\rho_i/2}.
  \end{equation}
  If $I_{ij}=\Gamma_{ij}/2$ for all the indicated pairs, this gives
  \begin{equation}\label{eq:stability}
    |\ell(x)-\ell_L(x)|
    \le \tfrac12\sum_{i\notin B} x_i h_i .
  \end{equation}
  In particular, suppose that all $h_i$ vanish and that
  $I_{ij}<\infty$ for all $i\notin B$ and $j\in B$.  Then, in part~1
  of Theorem~\ref{thm:rank}, the requirement that $\ell$ and
  $\ell_\Gamma$ agree on all bivariate margins corresponding to
  pairs $(i,j)$ with $i\notin B$ and $j\in B$ can be replaced by the
  single equality
  \begin{displaymath}
    \sum_{j\in B}\beta_{ij}I_{ij}
    =\tfrac12\sum_{j\in B}\beta_{ij}\Gamma_{ij}
  \end{displaymath}
  for each $i\notin B$.
\end{proposition}
\begin{proof}
  Fix $b\in B$, translate $v_b$ to the origin and identify $L$
  with $\R^m$. Put $I_{ii}=0$. For every $i\in D$, $I_{ib}$ is
  finite by assumption or~\eqref{eq:varianceprice}.
  Since $P_i\ll P_b$ and $P_b\{\eta_b=0\}=0$, we have
  \begin{displaymath}
    0=P_i\{\eta_b=0\}
    =\E_Q[\eta_i\one_{\{\eta_b=0\}}],\qquad i\in D.
  \end{displaymath}
  By nonnegativity, all $\eta_i$ vanish $Q$-almost surely on
  $\{\eta_b=0\}$. Consequently, putting $R_i=\eta_i/\eta_b$ on
  $\{\eta_b>0\}$, we obtain
  \begin{displaymath}
    R_i=\frac{\dd P_i}{\dd P_b}
    \quad P_b\text{-almost surely},\qquad
    \ell(x)=\E_Q\max_i x_i\eta_i
    =\E_{P_b}\max_i x_iR_i.
  \end{displaymath}

  By~\eqref{eq:ratio}, agreement of the $B$-margins implies that the
  joint distribution of $(R_j)_{j\in B}$ under $P_b$ coincides with
  that of the corresponding spectral ratios in the reference
  H\"usler--Reiss model.  Since $v_b=0$, it follows
  from~\eqref{eq:gram} that the random vector
  \begin{displaymath}
    Y=\bigl(\log R_j+\tfrac12\|v_j\|^2\bigr)_
    {j\in B\setminus\{b\}}
  \end{displaymath}
  is centered Gaussian with covariance entries
  $\tfrac12(\Gamma_{jb}+\Gamma_{kb}-\Gamma_{jk})=v_j^\top v_k$.  Let
  $M$ be the $m\times m$ matrix whose rows are $v_j^\top$,
  $j\in B\setminus\{b\}$. Since these vectors form a basis of
  $L=\R^m$, the matrix $M$ is invertible.  Moreover, the covariance
  matrix of $Y$ is $MM^\top$.  Consequently, $Z=M^{-1}Y$ is a standard
  Gaussian vector under $P_b$, and
  \begin{displaymath}
    \log R_j=v_j^\top Z-\tfrac12\|v_j\|^2,
    \qquad j\in B.
  \end{displaymath}
  For $j=b$ this identity holds trivially since $R_b=1$
  and $v_b=0$. If $m=0$, we simply put $Z=0$.

  For $i\in D$ define $P_i^L$ by its density
  $R_i^L=\exp\{(v_i^L)^\top Z-\|v_i^L\|^2/2\}$ with respect to $P_b$.
  Then $\ell_L(x)=\E_{P_b}\max_i x_iR_i^L$ and $R_j^L=R_j$ for
  $j\in B$.  For $i\notin B$, using~\eqref{eq:affine-coordinates}, we
  obtain
  \begin{align*}
    \sum_{j\in B}\beta_{ij}\log R_j
    =(v_i^L)^\top Z
    -\tfrac12\sum_{j\in B}\beta_{ij}\|v_j\|^2
    =\log R_i^L
    -\tfrac12\sum_{j\in B}\beta_{ij}\|v_j-v_i^L\|^2,
  \end{align*}
  where the second equality follows from
  \begin{displaymath}
    \sum_{j\in B}\beta_{ij}\|v_j-v_i^L\|^2
    =\sum_{j\in B}\beta_{ij}\|v_j\|^2-\|v_i^L\|^2.
  \end{displaymath}
  For each $j\in B$ the density $R_j$ is positive $P_b$-almost
  surely, so $f=R_i/R_j$ is a version of $\dd P_i/\dd P_j$.
  Since
  \[
    \E_{P_i}(\log f)^-
    =\int_{\{0<f<1\}} (-f\log f)\,\dd P_j\le 1/e,
  \]
  finiteness of $I_{ij}$ implies that $\log(R_i/R_j)$ is
  integrable under $P_i$. Thus we may integrate a linear
  combination of these log ratios with coefficients of either sign.
  Since $\sum_{j\in B}\beta_{ij}=1$, we obtain
  \begin{displaymath}
    \log\frac{R_i}{R_i^L}
    =\sum_{j\in B}\beta_{ij}
    \left(\log\frac{R_i}{R_j}
      -\tfrac12\|v_j-v_i^L\|^2\right)
    \quad P_i\text{-almost surely}.
  \end{displaymath}
  Taking expectations under $P_i$ and using
  $\E_{P_i}\log(R_i/R_j)=I_{ij}$ together with
  $\|v_j-v_i^L\|^2=\Gamma_{ij}-h_i^2$ yields
  \begin{equation}\label{eq:residual}
    D_{\rm KL}(P_i\Vert P_i^L)
    =\sum_{j\in B}\beta_{ij}
    \bigl(I_{ij}-\tfrac12\|v_j-v_i^L\|^2\bigr)
    =\tfrac12 h_i^2+
    \sum_{j\in B}\beta_{ij}
    \bigl(I_{ij}-\tfrac12\Gamma_{ij}\bigr)
    =\rho_i.
  \end{equation}
  In particular $\rho_i$ is nonnegative even if some affine
  coordinates are negative.
  By Pinsker's inequality \citep[Lemma~2.5(i)]{Tsybakov2009}
  and~\eqref{eq:residual},
  \begin{displaymath}
    \E_{P_b}(R_i-R_i^L)_+
    =\E_{P_b}(R_i^L-R_i)_+
    =d_{\rm TV}(P_i,P_i^L)
    \le\sqrt{\tfrac12 D_{\rm KL}(P_i\Vert P_i^L)}
    =\sqrt{\rho_i/2},\qquad i\notin B,
  \end{displaymath}
  where $d_{\rm TV}(P,P')=\sup_C|P(C)-P'(C)|$ over measurable $C$.
  Since $R_j=R_j^L$ for $j\in B$, we have
  \[
    \max_i x_iR_i-\max_i x_iR_i^L
    \le\sum_{i\notin B}x_i(R_i-R_i^L)_+ .
  \]
  Taking expectations and interchanging the two families of
  ratios proves~\eqref{eq:stability-rho} and hence~\eqref{eq:stability}.
\end{proof}

Proposition~\ref{prop:projection} also quantifies the effect
of errors in the relative entropies. If
$|I_{ij}-\Gamma_{ij}/2|\le\varepsilon_i$ for all
$i\notin B$ and $j\in B$, then~\eqref{eq:stability-rho}
yields
\begin{displaymath}
  |\ell(x)-\ell_L(x)|
  \le\frac12\sum_{i\notin B}x_i
  \biggl(h_i^2+2\varepsilon_i
  \sum_{j\in B}|\beta_{ij}|\biggr)^{1/2}.
\end{displaymath}
The factor $\sum_{j\in B}|\beta_{ij}|$ equals one if
$v_i^L$ belongs to the convex hull of the points $v_j$,
$j\in B$, and is strictly larger than one otherwise.

The constant $1/2$ in~\eqref{eq:stability} is optimal.  Indeed, let
$d=2$, $B=\{1\}$, $\eta_1=1$, and let $\eta_2$ take the values
$1\pm\delta$ with equal probabilities, where $0<\delta<1$. Then
\begin{displaymath}
  I_{21}=\E_Q[\eta_2\log\eta_2]
  =\tfrac12\bigl((1+\delta)\log(1+\delta)
  +(1-\delta)\log(1-\delta)\bigr).
\end{displaymath}
Choose the reference variogram with $\Gamma_{12}=2I_{21}$.  Since
$L=\{v_1\}$, we have $h_2^2=\Gamma_{12}\sim\delta^2$ as
$\delta\downarrow0$ and $\ell_L(1,1)=1$. Hence
\begin{displaymath}
  \frac{\ell(1,1)-\ell_L(1,1)}{h_2}
  =\frac{\E_Q\max(1,\eta_2)-1}{h_2}
  =\frac{\delta}{2h_2}\longrightarrow\frac12.
\end{displaymath}

\begin{proof}[Proof of part~1 of Theorem~\ref{thm:rank}]
  Fix $b\in B$ and use the notation of the proof of
  Proposition~\ref{prop:projection}. The $q+1$ affinely independent
  points $v_j$, $j\in B$, span
  $\R^q$ affinely, so $L=\R^q$ and $h_i=0$ for every $i\in D$.
  Furthermore,
  agreement of the prescribed bivariate margins implies
  $I_{ij}=\Gamma_{ij}/2$ for all $i\notin B$ and $j\in B$,
  by~\eqref{eq:varianceprice}. Thus~\eqref{eq:residual} gives
  $D_{\rm KL}(P_i\Vert P_i^L)=\rho_i=0$ for each $i\notin B$.
  It follows that $P_i=P_i^L$, so $R_i=R_i^L$ $P_b$-almost surely.
  Hence $\ell=\ell_L=\ell_\Gamma$.
\end{proof}

\subsection{Identification from option prices}
\label{sec:optionid}

Fix a maturity and divide each terminal asset price by its positive
forward price. Denote the resulting nonnegative random variables by
$R_1,\ldots,R_n$, with $\E_P R_i=1$ under the pricing measure $P$. We
use undiscounted prices throughout this subsection. Add the constant
payoff $R_d=1$, where $d=n+1$, and use $\eta_i=R_i$ and $Q=P$
in~\eqref{eq:spectral}. Since $\dd P_i=\eta_i\,\dd Q=R_i\,\dd P$ and
$R_d=1$, we have $P_d=P$. For $i\le n$ and $j\in D\setminus\{i\}$, put
\begin{equation}\label{eq:exchange}
  C_{ij}(K)=\E_P(R_i-KR_j)_+=\ell_{ij}(1,K)-K,\qquad K>0.
\end{equation}
For $j=d$ this is a call on asset $i$. For $j\le n$ it is an option to
exchange $K$ units of asset $j$ for one unit of asset $i$, in the
above normalization \citep{Margrabe1978}. By~\eqref{eq:entropy}, the
option prices $C_{ij}(K)$ for all strikes $K>0$ determine the relative
entropy
\begin{equation}\label{eq:optionarea}
  I_{ij}=\int_0^\infty\bigl(C_{ij}(K)-(1-K)_+\bigr)\,\frac{\dd K}{K}.
\end{equation}

A call on the maximum of the first $q$ assets, with quantities
$a_1,\ldots,a_q\ge0$, has price
\begin{equation}\label{eq:maxcall}
  \E_P\bigg(\max_{1\le j\le q}a_jR_j-K\bigg)_+
  =\ell\bigg(\sum_{j=1}^q a_je_j+Ke_d\bigg)-K .
\end{equation}
The case of two assets was studied by \citet{Stulz1982}.
For $q\ge2$ it matters that the quantities $a_1,\ldots,a_q$ may vary.
For fixed $a=(a_1,\ldots,a_q)$ put $M_a=\max_{1\le j\le q}a_jR_j$
and $C(a,K)=\E_P(M_a-K)_+$. The right derivative satisfies
$-\partial_K^+C(a,K)=P\{M_a>K\}$ by dominated convergence.
Thus the call prices at all positive strikes determine the law of
$M_a$, which in general does not determine the joint law of the
underlying assets. Varying the quantities determines the entire joint
distribution, since, for $x_1,\ldots,x_q>0$,
\begin{displaymath}
  P\{R_1\le x_1,\ldots,R_q\le x_q\}
  =P\left\{\max_{1\le j\le q}\frac{R_j}{x_j}\le1\right\}.
\end{displaymath}
In fact, for $K,K_0>0$, homogeneity gives
\[
  C(a,K)=\frac{K}{K_0}\,C\left(\frac{K_0}{K}a,K_0\right).
\]
Thus one positive strike $K_0$ suffices if all nonnegative quantities
are allowed, and $K=0$ follows by continuity. See
\citet[Theorem~2.1(ii) and Remarks~2.2--2.3]{MolchanovSchmutz2010}.
For related representations see \citet{FalkStupfler2019}.

To identify the joint distribution of all $n$ assets under the
assumptions of the following corollary, it suffices to know, for each
remaining asset $i$, $q<i\le n$, the $q+1$ integrals $I_{ij}$,
$j\in\{1,\ldots,q,d\}$, defined in~\eqref{eq:optionarea}. The integral
$I_{id}$ is obtained from call prices on asset $i$, while the other
$q$ integrals are obtained from the prices of options to exchange each
of the first $q$ assets for asset $i$.

\begin{corollary}\label{cor:optionid}
  Let $1\le q<n$ and let $v_1,\ldots,v_n\in\R^q$, with
  $v_1,\ldots,v_q$ linearly independent. Put $v_d=0$. Suppose
  that the prices in~\eqref{eq:maxcall} agree for all nonnegative
  quantities and positive strikes with those in the reference
  Black--Scholes model with
  \begin{displaymath}
    R_j^*=\exp\big\{v_j^\top Z^*-\tfrac12\|v_j\|^2\big\},
    \qquad j=1,\ldots,n,\qquad Z^*\sim N_q(0,I_q).
  \end{displaymath}
  If the integrals in~\eqref{eq:optionarea} satisfy
  $I_{ij}=\tfrac12\|v_i-v_j\|^2$, $q<i\le n$, $j\in\{1,\ldots,q,d\}$,
  then there is a standard Gaussian vector $Z$ under $P$ such that
  \begin{displaymath}
    R_i=\exp\{v_i^\top Z-\tfrac12\|v_i\|^2\}
    \quad P\text{-almost surely},\qquad i=1,\ldots,n.
  \end{displaymath}
  Thus the prices determine the joint law at maturity under $P$
  and the price of every integrable European payoff on these assets.
\end{corollary}
\begin{proof}
  Put $B=\{1,\ldots,q,d\}$. Equation~\eqref{eq:maxcall} gives the
  H\"usler--Reiss $B$-margin with $\Gamma_{ij}=\|v_i-v_j\|^2$.
  Apply Proposition~\ref{prop:projection} with $b=d$. Since
  $v_1,\ldots,v_q$ form a basis of $\R^q$, all $h_i$ vanish.
  For the vector $Z$ recovered from $R_1,\ldots,R_q$ in the proof
  of that proposition, \eqref{eq:residual} gives $P_i=P_i^L$.
  Equating their densities with respect to $P_d=P$ yields the
  assertion.
\end{proof}

The prices also determine the remaining vectors once $v_1,\ldots,v_q$
have been chosen. For $q<i\le n$, the $q$ equations
\begin{displaymath}
  v_j^\top v_i=I_{id}+I_{jd}-I_{ij},\qquad j=1,\ldots,q,
\end{displaymath}
determine $v_i$ uniquely. It remains to check that
$\|v_i\|^2=2I_{id}$.

\subsection{Nonuniqueness for lower-order margins}

\begin{proof}[Proof of the nonuniqueness assertion of Theorem~\ref{thm:rank}]
  Translate the points so that $v_b=0$ for a chosen $b\in D$.  Let $p$
  be the standard Gaussian density on $\R^q$ and put
  $\eta_i(z)=\exp\{v_i^\top z-\|v_i\|^2/2\}$, so $\eta_b=1$.  For a
  standard Gaussian random vector $Z$ in $\R^q$, the factors
  $\eta_i(Z)$, $i\in D$, generate $\ell_\Gamma$.  We shall perturb the
  density $p$ while keeping the functions $\eta_i$ fixed.

  Let $\mathcal N$ consist of the nonempty sets $A\subseteq D$ for
  which the points $v_i$, $i\in A$, lie in a proper affine subspace.
  For each $A\in\mathcal N$ choose a nonzero vector $w_A$ perpendicular
  to every difference $v_i-v_j$ with $i,j\in A$. Translation by $w_A$
  changes every factor in $A$ by the same multiplier. Thus, with
  $c_A=w_A^\top v_i$ for any $i\in A$,
  \[
    M_A(z+w_A)=e^{c_A}M_A(z),\qquad
    M_A(z)=\max_{i\in A}x_i\eta_i(z).
  \]
  This tells us how to cancel the effect of moving a small amount of
  density. For every smooth compactly supported $f$, put
  $T_A f(z)=f(z-w_A)-e^{c_A}f(z)$.  A change of variables in the first
  term gives, for all weights on $A$,
  \[
    \int_{\R^q} M_A(z)T_A f(z)\,\dd z
    =\int_{\R^q}\Bigl(M_A(z+w_A)-e^{c_A}M_A(z)\Bigr)f(z)\,\dd z=0.
  \]
  To preserve all these margins simultaneously, put
  \[
    g=\left(\prod_{B\in\mathcal N}T_B\right)f,\qquad
    f_A=\left(\prod_{\substack{B\in\mathcal N\\ B\ne A}}T_B\right)f
    \quad(A\in\mathcal N).
  \]
  Each $T_B$ is a linear combination of a translation and the
  identity, so $g$ and all $f_A$ are smooth and compactly supported.
  The operators commute, whence $g=T_A f_A$ for every $A\in\mathcal N$.
  Applying the preceding identity to $f_A$ yields
  \begin{displaymath}
    \int_{\R^q}M_A(z)g(z)\,\dd z
    =\int_{\R^q}M_A(z)T_A f_A(z)\,\dd z=0.
  \end{displaymath}
  Thus the same $g$ works for all $A\in\mathcal N$ and all choices
  of weights on $A$. In particular, since $q\ge1$, every singleton
  $\{i\}$ belongs to $\mathcal N$. Taking $A=\{i\}$ and $x_i=1$ gives
  \begin{displaymath}
    \int_{\R^q}\eta_i(z)g(z)\,\dd z=0,\qquad i\in D.
  \end{displaymath}
  For $i=b$, we have $\eta_b(z)=1$ since $v_b=0$, whence
  $\int_{\R^q}g(z)\,\dd z=0$.  Moreover, each $T_A$ is injective on
  compactly supported functions, since $T_A f=0$ implies
  $f(z-nw_A)=e^{nc_A}f(z)$ for every positive integer $n$, and the
  left-hand side vanishes for sufficiently large $n$.  Hence $g\ne0$
  whenever $f\ne0$.

  It remains to preserve the values on the finite set $E$.  For fixed
  $x\in E\setminus\{0\}$, consider two terms $x_i\eta_i(z)$ and
  $x_j\eta_j(z)$ with $x_i,x_j>0$ and $v_i\ne v_j$. These terms are
  equal precisely when
  \begin{displaymath}
    (v_i-v_j)^\top z
    =\log(x_j/x_i)+\tfrac12(\|v_i\|^2-\|v_j\|^2).
  \end{displaymath}
  This hyperplane separates the region where
  $x_i\eta_i(z)>x_j\eta_j(z)$ from the region where
  $x_i\eta_i(z)<x_j\eta_j(z)$.  If $v_i=v_j$, the ratio of the two
  terms is constant.  Choose a ball missing all the finitely many
  hyperplanes for all $x\in E$, and support a nonzero $f$ in a smaller
  concentric ball. Choose the lengths of the $w_A$, and hence the
  corresponding $c_A$, so that $\sum_A\|w_A\|$ is smaller than
  the difference of the radii. Every translate of $f$ in the
  expansion of $g$ then lies in the first ball.

  For each $x\in E\setminus\{0\}$ one can therefore choose a fixed
  index $i(x)$ attaining the maximum throughout this ball. Since the
  support of $g$ is contained in the ball and
  $\int_{\R^q}\eta_i(z)g(z)\,\dd z=0$ for every $i\in D$, we obtain
  \begin{displaymath}
    \int_{\R^q}\max_i x_i\eta_i(z)\,g(z)\,\dd z
    =x_{i(x)}\int_{\R^q}\eta_{i(x)}(z)\,g(z)\,\dd z=0.
  \end{displaymath}
  Since $p$ is bounded away from zero on the compact support of $g$,
  $p+\varepsilon g$ is a probability density for all sufficiently
  small $|\varepsilon|$. The factors retain their unit means and the
  resulting function $\ell_\varepsilon$ has all the required values.
  To distinguish these functions, apply~\eqref{eq:ratio} with $A=D$.
  Since $\eta_b=1$, $\ell_\varepsilon$ determines the joint law of the
  factors. Their logarithms determine $z$ because the vectors $v_i$
  span $\R^q$. Hence $\ell_\varepsilon$ determines the density
  $p+\varepsilon g$ up to null sets, and distinct $\varepsilon$ give
  distinct functions.

  Every set of at most $q$ points lies in a proper affine subspace.
  Taking $E=\{0,1\}^d$ also preserves all extremal coefficients.
  Conversely, the margins of order $q+1$ include the $B$-margin in
  part~1 and give the required pairs by restriction.
\end{proof}

\begin{example}
  Consider Figure~\ref{fig:projection} with $d=4$. If $v_4$ lies in
  the plane of the three noncollinear points $v_1,v_2,v_3$, the
  trivariate margins determine the joint law. Moving $v_4$ a
  distance $h_4>0$ perpendicular to the plane destroys uniqueness,
  however small $h_4$ is. Yet every compatible value of $\ell(x)$
  lies within $x_4h_4/2$ of $\ell_L(x)$ by~\eqref{eq:stability}.
  Thus the possible values differ by at most $x_4h_4$.
\end{example}

\subsection{Calls on a maximum}\label{sec:maxcalls}

We first apply the stability bound~\eqref{eq:stability} to the pricing
of calls on maxima.  Under the assumptions of
Proposition~\ref{prop:projection}, with $I_{ij}=\Gamma_{ij}/2$
for the indicated pairs, $d\in B$ and $v_d=0$, let
$C(K)$ and $C_L(K)$ denote the undiscounted prices of a call on
$\max_{i\le n}a_iR_i$ with strike $K$ in the given model and in the
projected Gaussian model obtained by projecting $v_i$ onto $L$,
respectively.  By~\eqref{eq:maxcall}, taking $x=(a_1,\ldots,a_n,K)$
in~\eqref{eq:stability} and observing that $d\in B$, we obtain a bound
on the pricing error that is independent of the strike,
\begin{displaymath}
  \sup_{K>0}|C(K)-C_L(K)|
  \le \tfrac12\sum_{i\notin B}a_i h_i .
\end{displaymath}

We next investigate whether the prices of calls on maxima of smaller
collections of assets determine the joint law of all assets.

\begin{example}[Two assets driven by one Gaussian factor]
  Take $n=2$, $q=1$, $v_i=\Delta_i>0$ for $i=1,2$, and
  $v_3=0$ in Corollary~\ref{cor:optionid}. Suppose the call prices
  on the first asset agree with the reference model at all strikes.
  Then the two equalities $I_{23}=\Delta_2^2/2$ for calls on the
  second asset and $I_{21}=(\Delta_2-\Delta_1)^2/2$ for exchange
  options suffice to identify the joint law.

  In fact, put $a=\Delta_2/\Delta_1$. By~\eqref{eq:residual} with
  $(\beta_{21},\beta_{23})=(a,1-a)$, it suffices that both areas be
  finite and
  \[
    a I_{21}+(1-a)I_{23}=\tfrac12 a(1-a)\Delta_1^2 .
  \]
  The difference between the two sides is $D_{\rm KL}(P_2\Vert P_2^L)$,
  even when $1-a<0$. Hence $P_2=P_2^L$. Eliminating the common
  Gaussian factor gives
  \[
    R_2=R_1^a\exp\{\tfrac12\Delta_2(\Delta_1-\Delta_2)\}
    \quad P\text{-almost surely}.
  \]
  Thus agreement of individual call and exchange option prices at
  all strikes determines the price of a call on the maximum at
  every strike, even among arbitrary competing models.
\end{example}

Suppose $v_d=0$ and the vectors $v_1,\ldots,v_n$ of the reference
model span $\R^q$, with $2\le q\le n$. A call on the maximum of at
most $q-1$ assets involves at most $q$ coordinates, including the
constant payoff. Exchange options involve only two.  By part~2 of
Theorem~\ref{thm:rank}, infinitely many distinct joint laws reproduce
the reference prices of all exchange options and all calls on weighted
maxima of at most $q-1$ assets, for all nonnegative quantities and
positive strikes. Moreover, these laws can simultaneously reproduce the
reference prices of any prescribed finite collection of calls on
weighted maxima of $q$ or more assets, each with specified quantities
and strike. Indeed, choosing $b=d$ in the proof of part~2 gives
$\eta_d=1$ throughout the perturbation, and distinct functions
$\ell_\varepsilon$ imply distinct joint laws by~\eqref{eq:spectral}.

Consider two assets whose logarithmic returns in the reference
Black--Scholes model have a nonsingular covariance
matrix. Equivalently, the vectors $v_1,v_2\in\R^2$ are linearly
independent. Since $v_3=0$, the three points $v_1,v_2,v_3$ are
affinely independent. By part~2 of Theorem~\ref{thm:rank}, the
individual call prices and the exchange option prices at all strikes
leave the joint law of the two asset prices undetermined.  We show
that the price of a call on their maximum can be increased or
decreased at all unprescribed strikes simultaneously. The construction
applies in any dimension with full affine rank.

\begin{proposition}\label{thm:perturb}
  Let $\ell_\Gamma$ have affine rank $q=d-1$, with
  $d\ge3$.  Let $E\subseteq(0,\infty)^d$ and define
  \begin{displaymath}
    S=\left\{
      \left(\log\frac{a_1}{a_d},\ldots,
        \log\frac{a_{d-1}}{a_d}\right):
      a\in E
    \right\}.
  \end{displaymath}
  Suppose that $S$ is a proper closed subset of $\R^{d-1}$.  This
  condition is automatically satisfied if $E$ is finite.  There exist
  stable tail dependence functions $\ell_-,\ell_+$ such that for every
  $x\in(0,\infty)^d$ outside the rays through $E$,
  \begin{displaymath}
    \ell_-(x)<\ell_\Gamma(x)<\ell_+(x).
  \end{displaymath}
  All three functions agree on $E$, hence also on all positive
  multiples of its points, and on every proper face of $[0,\infty)^d$.
  Only $\ell_\Gamma$ is H\"usler--Reiss. If $E$ contains the vector
  $(1,\ldots,1)$, all three functions have the same extremal
  coefficients.
\end{proposition}

The use of log ratios reflects the homogeneity of the stable
tail dependence function. Indeed, two positive vectors have
the same log ratios if and only if they are positive multiples
of one another. Thus each point of $S$ corresponds to exactly
one ray through a point of $E$.

\begin{proof}
  Choose affinely independent $v_1,\ldots,v_d\in\R^{d-1}$ with
  $\|v_i-v_j\|^2=\Gamma_{ij}$. Then $w_j=(v_j,1)$ are linearly
  independent and preserve these distances. For a standard Gaussian
  vector $Z$ in $\R^d$, put $X_j=w_j^\top Z-\|w_j\|^2/2$.
  Thus $X$ has a nonsingular Gaussian density $p$, distribution
  function $G$, and $\ell_\Gamma(x)=\E\max_j x_j e^{X_j}$.

  Write $\pi(z)=(z_1-z_d,\ldots,z_{d-1}-z_d)$. For $x\in(0,\infty)^d$ and $t>0$,
  put $z_t=(\log t)\one-\log x$, with componentwise logarithms. Then
  \[
    \Pp\{\max_j x_j e^{X_j}\le t\}=G(z_t),
    \qquad -\pi(z_t)=\pi(\log x).
  \]
  We therefore perturb $G$ by a function vanishing precisely where
  $-\pi(z)\in S$.

  Choose a nonnegative $C^d$ function $H$ on $\R^{d-1}$ with zero set $S$ and
  bounded derivatives of orders $0,\ldots,d$. Indeed, cover $S^c$
  by countably many open balls $B_n$ with $\overline B_n\subset S^c$.
  Take smooth nonnegative functions $f_n$ positive precisely on $B_n$,
  rescaled so that $\sup|D^\alpha f_n|\le 2^{-n}$ for $|\alpha|\le d$.
  Then $H=\sum_n f_n$ has the required properties by uniform
  convergence of the series and its derivatives. Set
  \[
    F(z)=H(-\pi(z))p(z)^2,\qquad g=\partial_1\cdots\partial_d F.
  \]
  Each derivative of $p^2$ of order $k$ is $p^2$ times a polynomial
  of degree at most $k$, since $\log p$ is quadratic. Hence
  $|D^\alpha F(z)|\le C(1+\|z\|^d)p(z)^2$ for $|\alpha|\le d$.
  In particular, $|g|/p$ is bounded, so $p_\pm=p\mp\varepsilon g$
  are nonnegative for sufficiently small $\varepsilon>0$ (the signs
  are chosen to correspond to $\ell_\pm$).
  Function $F$ and its derivatives up to order $d$ vanish at infinity. Thus integrating
  $g$ over any one coordinate gives zero, while integrating over
  $\prod_j(-\infty,z_j]$ gives $F(z)$. Consequently $p_\pm$ are
  probability densities with the same proper margins as $p$ and
  distribution functions $G_\pm=G\mp\varepsilon F$.

  For $X^\pm$ with densities $p_\pm$, put
  $\ell_\pm(x)=\E\max_j x_j e^{X_j^\pm}$. The common proper margins
  give $\E e^{X_j^\pm}=1$ and agreement on all proper faces, so these
  are stable tail dependence functions with the required boundary
  values. For $x\in(0,\infty)^d$, integrating the tails gives
  \[
    \ell_\pm(x)-\ell_\Gamma(x)
    =\pm\varepsilon H(\pi(\log x))\int_0^\infty p(z_t)^2\,\dd t.
  \]
  The integral is positive and finite by Gaussian decay after
  substituting $s=\log t$. Thus equality holds precisely on the rays
  through $E$, where $\pi(\log x)\in S$. The strict inequalities
  hold at all other positive $x$, which exist since $S\ne\R^{d-1}$.
  As $d\ge3$, all bivariate margins are proper,
  so Proposition~\ref{prop:ident} excludes $\ell_\pm$ from the
  H\"usler--Reiss family. If $\one\in E$, agreement at every
  $\one_A$, $A\subseteq D$, gives identical extremal coefficients.
\end{proof}

The closedness condition is necessary for this precise description
of the equality set. By homogeneity it suffices to take $x_d=1$,
and in log coordinates the equality set is closed by continuity.

\begin{example}[Two assets]
  For two assets with nonsingular Gaussian log returns in the
  reference model, let $\mathcal K$ be a relatively closed subset
  of $(0,\infty)$. Take $d=3$, $v_3=0$ and
  $E=\{(1,1,K):K\in\mathcal K\}$ in Proposition~\ref{thm:perturb}.
  Then $S=\{(-\log K,-\log K):K\in\mathcal K\}$ is closed and
  proper in $\R^2$.

  For each of the three densities $p_-,p,p_+$ in the proof, put
  $\eta_j=e^{X_j}$, $\dd P_3=\eta_3\dd Q$ and $R_i=\eta_i/\eta_3$,
  $i=1,2$. Since $\eta_3>0$, the ratios have unit means under $P_3$
  and $\ell(x)=\E_{P_3}\max(x_1R_1,x_2R_2,x_3)$. In the Gaussian
  case, tilting by $\eta_3=e^{Z_3-1/2}$ leaves the law of $(Z_1,Z_2)$
  unchanged, so the ratios have the reference Black--Scholes law.

  Agreement on proper faces gives identical individual call and
  exchange prices by~\eqref{eq:exchange}. For calls on the maximum,
  \eqref{eq:maxcall} gives $C_s^{\max}(K)=\ell_s(1,1,K)-K$,
  $s\in\{-,\Gamma,+\}$. Since distinct strikes give distinct rays,
  Proposition~\ref{thm:perturb} yields
  \[
   \begin{aligned}
    C_-^{\max}(K)=C_\Gamma^{\max}(K)=C_+^{\max}(K)&\qquad(K\in\mathcal K),\\
    C_-^{\max}(K)<C_\Gamma^{\max}(K)<C_+^{\max}(K)&\qquad(K>0,\ K\notin\mathcal K).
   \end{aligned}
  \]
  The same two competitors work for every unprescribed strike,
  even if $\mathcal K$ is an interval. If $1\in\mathcal K$, all
  three models have the same extremal coefficients. For calls on
  $\max(F_1R_1,F_2R_2)$ with forward prices $F_1,F_2>0$, the same
  price comparison follows by taking $E=\{(F_1,F_2,K):K\in\mathcal K\}$.
\end{example}

\section{Sharp bounds from extremal coefficients}\label{sec:bounds}

Within the H\"usler--Reiss family the pairwise extremal coefficients
determine the whole law by~\eqref{eq:recover}, and
Corollary~\ref{cor:hr-pair-bound} quantifies the effect of changing
them. Outside this family, Theorem~\ref{thm:rank} shows that even
all extremal coefficients together can leave infinitely many
possibilities. We now ask how large or small $\ell(x)$ can be
when $\theta(A)=\ell(\one_A)$ is known for some or all nonempty
$A\subseteq D$.

\subsection{Sharp bivariate bounds for a fixed extremal coefficient}

In the bivariate case, denote the extremal coefficient by
$\theta=\ell(1,1)$ and put $c=\theta-1\in[0,1]$.
For $a\ge b\ge0$ the exact bounds are
\begin{equation}\label{eq:two}
  \max\{a,ca+b\}\le\ell(a,b)\le a+cb .
\end{equation}
Indeed, subadditivity and homogeneity yield
\begin{displaymath}
  a(1+c)-(a-b)
  =\ell(a,a)-\ell(0,a-b)
  \le\ell(a,b)
  \le\ell(b,b)+\ell(a-b,0)
  =b(1+c)+(a-b).
\end{displaymath}
The result follows since $\ell(a,b)\ge a$. The functions
\begin{align*}
  \ell_-(a,b)=ca+\max\{(1-c)a,b\},\qquad 
  \ell_+(a,b)=c(a+b)+(1-c)\max\{a,b\}
\end{align*}
are sums of weighted maxima with coefficients adding up to one in
each coordinate. They therefore admit~\eqref{eq:spectral}, have
extremal coefficient $1+c$ and attain the lower and upper bounds
in~\eqref{eq:two}, respectively, for $a\ge b$.

By symmetry, $\ell_+$ attains the upper bound for all $a,b\ge0$. The
lower bound is attained by $\ell_-(a,b)$ when $a\ge b$ and by
$\ell_-(b,a)$ when $a\le b$.  However, if $0<c<1$, no single stable
tail dependence function attains the lower bound for all $a,b\ge0$.
Indeed, such a function would satisfy $\ell(1,1-c)=\ell(1-c,1)=1$.  By
convexity, its value at the midpoint of these two points cannot exceed
one. On the other hand, homogeneity gives
\begin{displaymath}
  \ell(1-c/2,1-c/2)
  =(1-c/2)(1+c)
  =1+\tfrac12c(1-c)>1,
\end{displaymath}
a contradiction.  For example, if $\theta=3/2$, then
$\tfrac34\le\ell(3/4,1/4)\le\tfrac78$.  Every value in this interval
is attained by a convex combination of $\ell_-$ and $\ell_+$. Within
the H\"usler--Reiss family with finite variogram, $\theta=2\Phi(\lambda)$
determines $\lambda$ uniquely and hence determines $\ell(a,b)$ for
all $a,b\ge0$. The endpoint $\theta=2$ occurs only in the limit
$\lambda\to\infty$.

\subsection{An upper bound in convex order}

Let $\Simp=\{u\in[0,\infty)^d:\sum_j u_j=1\}$. The \emph{angular measure}
$H$ on $\Simp$ is characterized by
\begin{equation}\label{eq:angular}
 \ell(x)=\int_{\Simp}\max_j x_ju_j\,H(\dd u),\qquad
 \int_{\Simp}u_j\,H(\dd u)=1\quad(j\in D).
\end{equation}
The measure is unique \citep{Pickands1981,Molchanov2008}. It has mass
$d$ and $H/d$ is a probability law with barycenter $\one/d$.
For probability laws $\mu,\nu$ on the simplex we write
$\mu\le_{\cx}\nu$ if $\int f\,\dd\mu\le\int f\,\dd\nu$ for every
continuous convex $f$.

Recall the subset representation of extremal coefficients
\citep{SchlatherTawn2002,StrokorbSchlather2015}. For a feasible
$\theta$ there are unique nonnegative $\tau_B$, indexed by
$\varnothing\ne B\subseteq D$, such that
\begin{equation}\label{eq:hit}
  \theta(A)=\sum_{B:B\cap A\ne\varnothing}\tau_B .
\end{equation}
In particular $\sum_{B\ni j}\tau_B=1$. Put $u_B=\one_B/|B|$.
The corresponding Tawn--Molchanov law
\citep[Theorem~8(b) and Definition~9]{StrokorbSchlather2015}
has angular measure and stable tail dependence function
given by
\begin{equation}\label{eq:TM}
  H_{\TM}=\sum_{B\ne\varnothing}|B|\tau_B\delta_{u_B},
  \qquad
  \ell_{\TM}(x)=\sum_{B\ne\varnothing}\tau_B\max_{j\in B}x_j .
\end{equation}
The pointwise inequality $\ell\le\ell_{\TM}$ is classical
\citep{StrokorbSchlather2015,MolchanovStrokorb2016,CorradiniStrokorb2024}.
The following coupling compares integrals of all convex functions
on the simplex.

\begin{figure}[htbp]
\centering
\begin{tikzpicture}[x=1cm,y=1cm,font=\small,line cap=round,line join=round]
 \node at (2.23,5.18) {\textbf{(a)}\enspace Select a layer by area};
 \fill[plane!20] (0,0) rectangle (4.8,1.2);
 \fill[sea!47] (0,1.2) rectangle (3.2,2.4);
 \fill[heightline!68] (0,2.4) rectangle (1.6,4.4);
 \draw[white,thick] (1.6,0)--(1.6,1.50) (1.6,2.10)--(1.6,2.4) (3.2,0)--(3.2,1.2);
 \draw[black!65,thin] (0,1.2)--(3.2,1.2) (0,2.4)--(1.6,2.4);
 \draw[black!70] (0,0)--(4.8,0)--(4.8,1.2)--(3.2,1.2)--(3.2,2.4)--(1.6,2.4)--(1.6,4.4)--(0,4.4)--cycle;
 \foreach \y/\h in {1.2/0.15,2.4/0.30,4.4/0.55}
     \draw[black!60] (0,\y)--(-.12,\y) node[left,text=black] {$\h$};
 \foreach \x/\idx in {.8/1,2.4/2,4/3}
     \node[below] at (\x,-.02) {$u_{\idx}$};
 \node at (.8,3.4) {$0.25$};
 \node at (1.60,1.8) {$0.30$};
 \node at (2.40,.60) {$0.45$};
 \node[anchor=west] at (1.8,3.4) {$B=\{1\}$};
 \node[anchor=west] at (3.4,1.8) {$\{1,2\}$};
 \node[anchor=west] at (5.0,.6) {$\{1,2,3\}$};
 \begin{scope}[shift={(8.15,0)}]
 \node at (2.55,5.18) {\textbf{(b)}\enspace Conditional law of $V$};
 \coordinate (a) at (0,0);
 \coordinate (b) at (5.10,0);
 \coordinate (c) at (2.55,4.41673);
 \coordinate (m) at (2.55,0);
 \coordinate (g) at (2.55,1.47224);
 \coordinate (u) at (1.9125,.66251);
 \draw[plane!60] (a)--(b)--(c)--cycle;
 \draw[black!27,densely dashed] (c)--(g) (b)--(g);
 \filldraw[fill=plane!6,draw=plane,thick] (a)--(m)--(g)--cycle;
 \filldraw[fill=heightline!68,draw=heightline] (a) circle(3.3pt) node[below=3pt,text=black] {$e_1$};
 \filldraw[fill=sea!47,draw=sea] (m) circle(3.3pt) node[below=3pt,text=black] {$u_{\{1,2\}}$};
 \filldraw[fill=plane!20,draw=plane] (g) circle(3.3pt) node[above right=1pt,text=black] {$u_{\{1,2,3\}}$};
 \node[below=3pt] at (b) {$e_2$};
 \node[right=1pt] at (c) {$e_3$};
 \fill[black] (u) circle(2.1pt);
 \draw[black,thin] (u)--(1.24,1.67) node[above] {$u$};
 \end{scope}
\end{tikzpicture}
\caption{Construction of the martingale coupling for
$u=(0.55,0.30,0.15)$. (a) The horizontal layers have
areas $0.25$, $0.30$ and $0.45$, from top to bottom.
(b) These areas give the conditional probabilities of
the three correspondingly coloured points on the simplex.
Their weighted barycenter is $u$, shown in black.}
\label{fig:layers}
\end{figure}
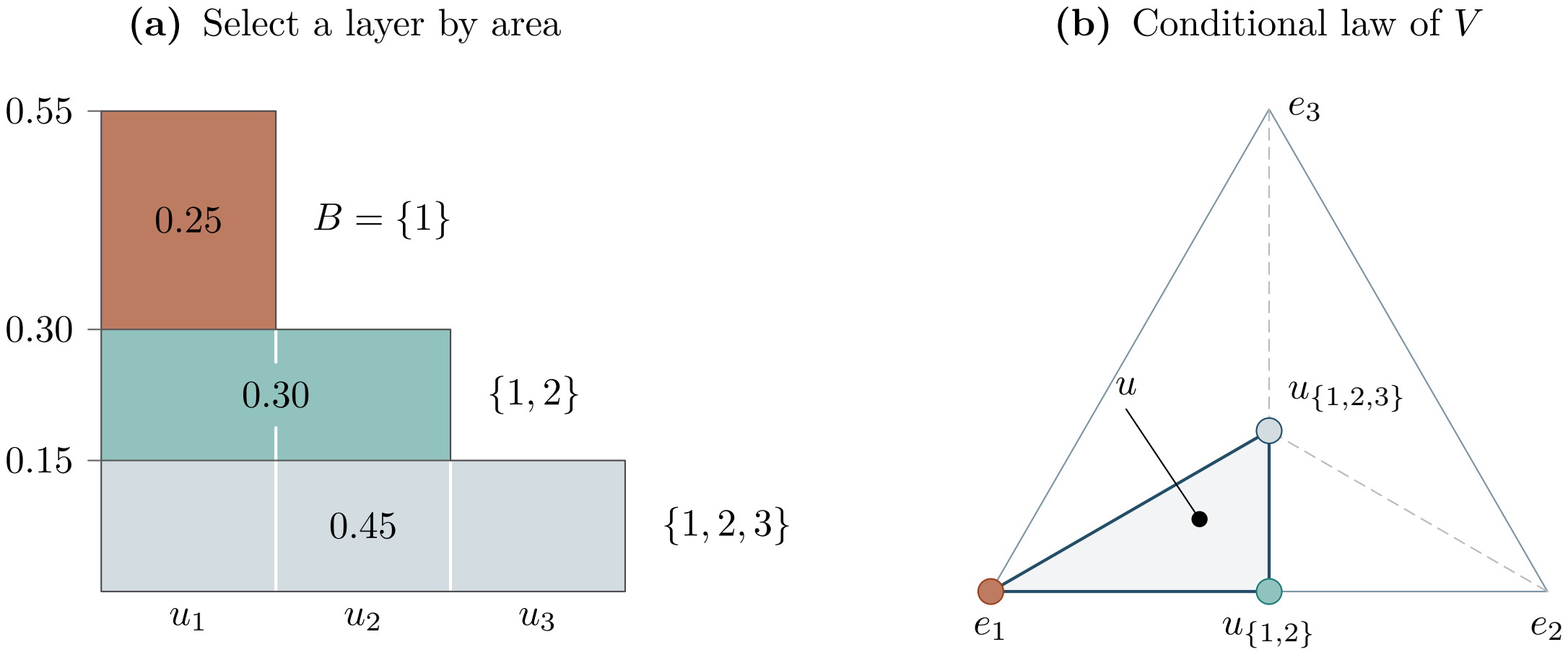

\begin{theorem}\label{thm:coupling}
  For every angular measure $H$ with extremal coefficients $\theta$,
  \[
    H/d\ \le_{\cx}\ H_{\TM}/d .
  \]
  There is a coupling $U\sim H/d$, $V\sim H_{\TM}/d$ such that
  $\E[V\mid U]=U$ and
  \begin{equation}\label{eq:gap}
    \E\|V-U\|^2=\theta(D)/d-\E\|U\|^2 .
  \end{equation}
  The right-hand side vanishes exactly when $H=H_{\TM}$.
\end{theorem}
\begin{proof}
  Let $U\sim H/d$. Given $U=u$, draw adjacent bars of unit width
  and heights $u_1,\ldots,u_d$ on the horizontal axis, as in
  Figure~\ref{fig:layers}(a). The total area is $\sum_j u_j=1$.
  At level $t\ge0$ the bars extending
  above $t$ have indices $B_t(u)=\{j:u_j>t\}$. For each nonempty
  $B\subseteq D$, the corresponding horizontal layer has thickness
  \[
    l_B(u)=\int_0^\infty\one_{\{B_t(u)=B\}}\,\dd t
  \]
  and area $|B|l_B(u)$.

  Choose a point uniformly from the union of
  the bars. If it falls in layer $B$, set $V=u_B$, the barycenter of
  the corresponding face of the simplex. Since the total area is one,
  the probability of selecting a layer is its area,
  $\Pp\{V=u_B\mid U=u\}=|B|l_B(u)$. For $u=(0.55,0.30,0.15)$ in
  Figure~\ref{fig:layers}(a), these areas, from top to bottom, are
  \[
    1\cdot(0.55-0.30)=0.25,\quad
    2\cdot(0.30-0.15)=0.30,\quad
    3\cdot 0.15=0.45.
  \]
  These are the probabilities
  of $e_1$, $u_{\{1,2\}}$ and $u_{\{1,2,3\}}$, respectively, in
  Figure~\ref{fig:layers}(b). Their weighted barycenter is the black
  point $u$. Indeed, in any dimension, summing the layer thicknesses
  in each bar gives
  \[
    \E[V\mid U=u]=\sum_{B\ne\varnothing}|B|l_B(u)u_B
       =\sum_{B\ne\varnothing}l_B(u)\one_B=u.
  \]

  For each nonempty $A\subseteq D$, the layer at level $t$ meets
  a bar in $A$ precisely when $t<\max_{j\in A}u_j$. Thus
  \[
     \max_{j\in A}u_j=\sum_{B:B\cap A\ne\varnothing}l_B(u).
  \]
  Integrating against $H$ and using~\eqref{eq:angular} and uniqueness
  in~\eqref{eq:hit} yields $\int_{\Simp}l_B(u)\,H(\dd u)=\tau_B$.
  Hence $\Pp\{V=u_B\}=|B|\tau_B/d$, so $V\sim H_{\TM}/d$
  by~\eqref{eq:TM}. Conditional Jensen's inequality gives the
  asserted convex order.

  Finally, $\E[V\mid U]=U$ and $\|u_B\|^2=1/|B|$ give
  \[
    \E\|V-U\|^2=\E\|V\|^2-\E\|U\|^2
      =\frac1d\sum_{B\ne\varnothing}\tau_B-\E\|U\|^2,
  \]
  proving~\eqref{eq:gap} by~\eqref{eq:hit}. This vanishes if the
  two laws coincide, and conversely a zero gap forces $U=V$
  almost surely.
\end{proof}

For $f(u)=\max_j x_ju_j$, the theorem gives the pointwise upper
bound. In two dimensions these tests already characterize convex
order for angular laws. Indeed, if $U\sim H/2$ then the Pickands
function satisfies
\begin{equation}\label{eq:pickands}
  A(t)=\ell(t,1-t)=1-t+2\E(U_1-(1-t))_+,\qquad 0\le t\le1 .
\end{equation}
We recover the call payoff from Section~\ref{sec:limit}, now with
the first angular coordinate as underlying variable. As the strike
ranges over $[0,1]$, these expectations determine convex order,
since $\E U_1=1/2$ and every piecewise linear convex function is an
affine function plus a nonnegative combination of positive parts.
Uniform approximation gives the assertion for continuous convex
functions.

The models in Proposition~\ref{thm:perturb} are pointwise
ordered but their angular laws are pairwise incomparable in convex
order. In fact, under convex order a single sum of areas suffices
for identification. Put
\[
  S(\ell)=\sum_{i<j}\int_0^1 \bigl(1-\ell(te_i+(1-t)e_j)\bigr)\,\dd t.
\]
Each term is the area between a bivariate Pickands function and
the constant one.

\begin{proposition}\label{prop:rigid}
  Let $H_1/d\le_{\cx}H_2/d$ and let $\ell_1,\ell_2$ be the associated
  stable tail dependence functions. Every coupling $U\sim H_1/d$,
  $V\sim H_2/d$ with $\E[V\mid U]=U$ satisfies
  \[
    \tfrac12\E\|V-U\|^2\le S(\ell_1)-S(\ell_2).
  \]
  Consequently, equality of the two sums of areas, in particular
  equality of all bivariate margins, implies equality of the laws.
\end{proposition}
\begin{proof}
  By Strassen's martingale coupling theorem \citep{Strassen1965}, two
  probability measures with finite first moments are ordered in convex
  order if and only if they admit a martingale coupling. Since
  $H_1/d\le_{\cx}H_2/d$ and both measures are supported by the compact
  simplex $\Simp$, there exist random vectors $U\sim H_1/d$ and
  $V\sim H_2/d$ on a common probability space such that
  $\E[V\mid U]=U$. Put $F(u)=\tfrac12\sum_{i<j}u_i u_j/(u_i+u_j)$,
  taking $0/0=0$.  The integral of $\min(ta,(1-t)b)$ over $[0,1]$ is
  $ab/(2(a+b))$.  Hence~\eqref{eq:angular} and the unit moments give
  $S(\ell_1)=d\,\E F(U)$ and $S(\ell_2)=d\,\E F(V)$.

  Let $u$ belong to the relative interior of $\Simp$, so that $u_i>0$
  for all $i$, and let $z\in\R^d$ satisfy $\sum_i z_i=0$. Then
  $u+tz\in\Simp$ for all sufficiently small $|t|$. Differentiating
  $t\mapsto F(u+tz)$ twice at $t=0$ yields
  \begin{align*}
    -D^2F(u)[z,z]
    =\sum_{i<j}\frac{(u_i z_j-u_j z_i)^2}{(u_i+u_j)^3}
    \ge \|u\|^2\|z\|^2-(u^\top z)^2
    \ge \|z\|^2/d .
  \end{align*}
  The first inequality uses $u_i+u_j\le1$ and the sum of squared
  minors. For the second, apply Cauchy--Schwarz to
  $u^\top z=(u-\one/d)^\top z$. Thus $F(u)+\|u\|^2/(2d)$ is concave on
  the simplex, including the boundary by continuity. Conditional
  Jensen's inequality and $\E\|V-U\|^2=\E\|V\|^2-\E\|U\|^2$ prove the
  claim.
\end{proof}

\subsection{When does one model attain all the lower bounds?}
\label{sec:when-does-one}

Fix the complete collection of extremal coefficients. Call a set $A$
\emph{active} if $\tau_A>0$ and write $\mathcal F$ for the family of
active sets. Consider the undirected graph whose vertices are the
active sets $A\in\mathcal F$. Two distinct vertices
$A,B\in\mathcal F$ are connected by an edge if and only
if $A\subsetneq B$ or $B\subsetneq A$. We call this
graph the \emph{inclusion graph} of $\mathcal F$. A chain is a
family totally ordered by inclusion. In an antichain no two distinct
members are comparable.

\begin{theorem}\label{thm:least}
  The extremal coefficients determine the max-stable law uniquely if
  and only if $\mathcal F$ is an antichain.  A single law minimizes
  $\ell(x)$ simultaneously for every $x\ge0$ if and only if each
  connected component of the inclusion graph is a chain.  In this
  case, for each connected component $C$ of the inclusion graph,
  define
  \begin{displaymath}
    z_C=\sum_{A\in C}\tau_A\one_A.
  \end{displaymath}
  Then the least stable tail dependence function is given by
  \begin{equation}\label{eq:least}
    \ell_{\min}(x)=\sum_C\max_{j\in D}x_jz_{C,j},
  \end{equation}
  where the sum extends over all connected components.  The
  corresponding normalized angular measure is also least in convex
  order.
\end{theorem}
\begin{proof}
  The extremal coefficients fix the total thickness of each
  layer. They leave open which layers occur together. In the
  notation of the proof of Theorem~\ref{thm:coupling},
  \begin{equation}\label{eq:layers}
    u=\sum_A l_A(u)\one_A,\qquad \int l_A(u)\,H(\dd u)=\tau_A .
  \end{equation}
  If $\tau_A=0$, then $l_A(u)=0$ for $H$-almost every $u$.  Recall
  that $B_t(u)=\{j\in D:u_j>t\}$ and that $l_A(u)$ is the length of
  the set of levels $t\ge0$ for which $B_t(u)=A$. Since
  $B_t(u)\subseteq B_s(u)$ whenever $s<t$, the sets $A$ with
  $l_A(u)>0$ are totally ordered by inclusion and thus form a
  chain. Moreover, this chain consists of active sets for $H$-almost
  every $u$.  For $t$ below the smallest positive coordinate of $u$,
  the cut meets the entire support $\{j:u_j>0\}$. This is the largest
  member of the chain.

  \emph{Merging nested sets.}  Represent an angular atom by a nonzero
  vector $z\ge0$, meaning mass $\|z\|_1$ at $z/\|z\|_1$. Its
  contribution to $\ell(x)$ is $\max_j x_jz_j$. If $A$ is a strict
  subset of $B$ and $s,t>0$, the two vectors $s\one_A,t\one_B$ can be
  replaced by the single vector $s\one_A+t\one_B$ without changing any
  extremal coefficient.  Indeed, the contribution to $\theta(K)$ is
  $s+t$ if $K$ meets $A$, $t$ if $K$ meets $B$ but misses $A$, and
  zero if $K$ misses $B$. Starting with the Tawn--Molchanov law, any
  such merger gives a different angular law, since the new atom has
  two distinct positive coordinate values. Conversely, an antichain
  forces a single positive layer in~\eqref{eq:layers}, and hence the
  Tawn--Molchanov law. This proves the uniqueness criterion.

  Suppose now that each component is a chain. For a component $C$
  put $S_C=\{u:\operatorname{supp}(u)\in C\}$. For $H$-almost
  every $u$, the support and all positive layers are active and
  belong to the same component, since every such layer is contained
  in the support. Thus, up to an $H$-null set, $u\in S_C$ if and
  only if some positive layer belongs to $C$, in which case all
  positive layers belong to $C$. Hence~\eqref{eq:layers} gives
  \[
    \int_{S_C}u\,H(\dd u)=\sum_{A\in C}\tau_A\one_A=z_C,
    \qquad H(S_C)=\|z_C\|_1 .
  \]
  Replace the mass on $S_C$ by a single atom at its barycenter
  $z_C/\|z_C\|_1$. To see why this preserves
  $\theta(K)$, suppose some set in $C$ meets $K$. Choose
  $j\in K$ in the smallest such set. By nesting, $j$ belongs
  to every set in $C$ meeting $K$, whence
  \[
    \max_{k\in K} z_{C,k}=z_{C,j}
      =\sum_{A\in C:\,A\cap K\ne\varnothing}\tau_A .
  \]
  If no set in $C$ meets $K$, both the maximum and the sum vanish. Jensen's inequality shows that the
  integral of any continuous convex function can only decrease.
  Taking $u\mapsto\max_j x_ju_j$ proves~\eqref{eq:least}.

  \emph{Sets below a given vertex.} Suppose one law minimizes
  $\ell(x)$ for every $x\ge0$. We examine $\ell(e_i+t e_j)$ for
  fixed $i\ne j$, first just to the right of $t=1$ and then for
  large $t$. The first comparison detects whether $u_i>u_j$.
  The second detects whether $u_j=0$.

  All admissible functions have the same value $\theta(\{i,j\})$
  at $t=1$. The common minimizer therefore minimizes
  \[
    \frac{\ell(e_i+(1+h)e_j)-\theta(\{i,j\})}{h}
    \qquad(h>0).
  \]
  At a tie, increasing the weight of $j$ makes $j$ a maximizing
  index. The pointwise difference quotients are bounded by $u_j$,
  so dominated convergence gives the right derivative
  \[
    \left.\frac{\mathrm d^+}{\mathrm d t}\ell(e_i+t e_j)\right|_{t=1}
      =\int u_j\one_{\{u_j\ge u_i\}}\,H(\dd u)
      =\sum_{B\ni j}\int_{\{u_j\ge u_i\}}l_B(u)\,H(\dd u).
  \]
  The common minimizer must minimize this derivative as well.

  Consider an active $B$ containing $j$. At a point with $l_B(u)>0$,
  the inequality $u_i>u_j$ requires a layer $A$ containing $i$
  and missing $j$. Indeed, any cut strictly between the two heights
  meets column $i$ and misses column $j$. By nesting, such a layer
  must satisfy $A\subsetneq B$. If there is no such active $A$,
  the contribution of $B$ to the derivative is therefore $\tau_B$
  for every admissible law.

  For all other $B$ the contribution can be made zero simultaneously
  for this fixed pair $i,j$. Start with the Tawn--Molchanov law.
  For each such $B$ choose one suitable $A$ and merge
  $\tau_B\one_B$ with a small portion $\varepsilon\one_A$ of
  $\tau_A\one_A$. Before normalization the resulting vector has
  coordinates $\tau_B+\varepsilon$ at $i$ and $\tau_B$ at $j$.
  Thus $u_i>u_j$ at the new atom. No set plays both roles, since
  each $B$ contains $j$ and each $A$ misses it. If several sets
  $B$ use the same $A$, split its weight into sufficiently many
  positive portions.

  Each summand has now attained its individual minimum. Hence any
  common minimizer must have $u_i>u_j$ almost everywhere on
  $\{l_B>0\}$ whenever such an $A$ exists. If incomparable active
  sets $A,A'$ lie inside one active $B$, choose $i\in A\setminus A'$
  and $j\in A'\setminus A$. Interchanging $i$ and $j$ forces both
  strict inequalities on $\{l_B>0\}$, a set of positive measure
  since $\tau_B>0$. This is impossible. The active subsets of
  every active set therefore form a chain.

  \emph{Sets above a given vertex.} For large $t$ subtract the
  contribution of coordinate $j$ alone. Since $\int u_j\,H(\dd u)=1$,
  dominated convergence gives
  \[
    \lim_{t\to\infty}\bigl(\ell(e_i+t e_j)-t\bigr)
     =\lim_{t\to\infty}\int (u_i-tu_j)_+\,H(\dd u)
     =\sum_{A\ni i}\int_{\{u_j=0\}}l_A(u)\,H(\dd u).
  \]
  The common minimizer also minimizes this limit. If no active
  superset of $A$ contains $j$, then $u_j=0$ almost everywhere on
  $\{l_A>0\}$, since the support itself is an active superset.
  Such an $A$ contributes its full weight $\tau_A$.

  The remaining contributions can all be made zero. For $j\in A$
  this is automatic. For each $A$ missing $j$ with an active
  superset $B$ containing $j$, merge the whole vector $\tau_A\one_A$
  with a small portion of $\tau_B\one_B$, splitting shared weights
  as before. This makes $u_j>0$ at the resulting atom. Consequently,
  in a common minimizer $u_j>0$ almost everywhere on $\{l_A>0\}$
  whenever some active superset of $A$ contains $j$.

  Fix an active $A$ and $i\in A$, and vary $j\notin A$. On the
  set $\{l_A>0\}$ of positive measure, the support of $u$ must
  therefore contain the union of all active supersets of $A$
  almost everywhere. It is itself one of these supersets, so it
  equals their union. Thus $A$ has a greatest active superset.
  Comparable sets share this greatest superset, so each component
  has a greatest member. Its active subsets form a chain by the
  preceding argument.
\end{proof}

For example, in dimension three let
$\tau_{\{1\}}=\tau_{\{1,2\}}=\tau_{\{2,3\}}=\tau_{\{3\}}=1/2$
and let all other weights vanish. The two components are chains,
and the common minimum is
\[
    \max(x_1,x_2/2)+\max(x_2/2,x_3).
\]
The same coefficients admit the distinct Tawn--Molchanov upper
bound. In dimension two, for $1<\theta(\{1,2\})<2$, the full set
contains two incomparable active singletons, which explains the
failure of a common minimum in~\eqref{eq:two}.

\subsection{Sharp bounds when only some coefficients are known}

Let $\mathcal A$ be a family of nonempty subsets of $D$ with specified
feasible values $\theta(A)$. Include all singletons with value one.
At a given $x\ge0$ the upper bound follows by maximizing the second
expression in~\eqref{eq:TM} over $\tau_B\ge0$ subject to~\eqref{eq:hit}
for $A\in\mathcal A$. Indeed, every admissible model supplies a
feasible vector of weights, and every feasible vector defines an
admissible Tawn--Molchanov model.

For the lower bound, group the angular vectors by decreasing
coordinate order. Within each group the maximum over any subset
is a fixed coordinate, so averaging preserves all prescribed
coefficients. The weighted maximum is convex, so this averaging
can only decrease the objective. For related optimization over
spectral measures see \citet{YuenStoevCooley2020}.

For a permutation $\pi=(\pi_1,\ldots,\pi_d)$ of $D$, write
$i_\pi(A)$ for the first member of $A$ in this list. We use one
vector $z^\pi\in[0,\infty)^d$ for each order and a scalar
$t_\pi$ for its weighted maximum.

\begin{proposition}\label{prop:lower}
For $x\ge0$ the smallest possible $\ell(x)$ is the value of the
finite linear program
\begin{equation}\label{eq:lp}
\begin{aligned}
  &\text{minimize}   &&\sum_\pi t_\pi\\
  &\text{subject to} &&z^\pi_{\pi_1}\ge\cdots\ge z^\pi_{\pi_d}\ge0
                                  &&\text{for every }\pi,\\
  &                 &&\sum_\pi z^\pi_{i_\pi(A)}=\theta(A)
                                  &&(A\in\mathcal A),\\
  &                 &&t_\pi\ge x_j z^\pi_j
                                  &&(j\in D,\ \text{every }\pi).
\end{aligned}
\end{equation}
There is a minimizing angular measure with at most
$\min(d!,|\mathcal A|)$ atoms.
\end{proposition}
\begin{proof}
Partition $\Simp$ into cells $S_\pi$ of decreasing coordinate order,
breaking ties by index. For any admissible $H$ put
$z^\pi=\int_{S_\pi}u\,H(\dd u)$. The ordering holds by integration.
On $S_\pi$ the maximum over $A$ equals $u_{i_\pi(A)}$, which gives
the equality constraints, including $\sum_\pi z^\pi_j=1$.
Furthermore,
\[
   \ell(x)=\sum_\pi\int_{S_\pi}\max_j x_j u_j\,H(\dd u)
        \ \ge\ \sum_\pi\max_j x_j z^\pi_j .
\]
Thus the program gives a lower bound. Conversely, for each nonzero
$z^\pi$ put mass $s_\pi=\sum_j z^\pi_j$ at $z^\pi/s_\pi$.
The ordering constraints ensure that the resulting measure has
the specified coefficients, even if some coordinates coincide.
Its value at $x$ is exactly $\sum_\pi\max_j x_jz^\pi_j$.
The admissible vectors $z^\pi$ form a compact set by the singleton
constraints, and at the minimum $t_\pi=\max_j x_jz^\pi_j$.

This gives at most $d!$ atoms. If their number exceeds $|\mathcal A|$,
the vectors $(\max_{j\in A}u_j)_{A\in\mathcal A}$ at the atoms are
linearly dependent. Perturb the positive masses along a dependence.
Both signs are initially feasible, so optimality forces the linear
objective to stay constant. Move until one mass vanishes and repeat.
\end{proof}

The construction has one vector for each coordinate order, so the
program can be large. When $x=\one_C$ for a nonempty set $C$, both
bounds can instead be found by optimizing the hitting sum for $C$
over the same subset weights used for the upper bound.

\section{A statistical interpretation}\label{sec:statistics}

A spectral generator $\eta$ on a probability space with law $Q$
defines probability measures $\dd P_j=\eta_j\dd Q$. Conversely, any
finite family $(P_j)_{j\in D}$ admits these densities, for example
with respect to $M=d^{-1}\sum_jP_j$. Suppose an observation is drawn
from $P_j$ with prior probability $w_j$, where $w\in\Simp$.
Choosing an index that maximizes $w_j\eta_j$, with ties resolved
by index, maximizes the probability of a correct decision. Indeed,
any deterministic rule $\delta$ has success probability
\[
   \int w_{\delta(y)}\eta_{\delta(y)}(y)\,Q(\dd y)
       \le\int\max_j w_j\eta_j(y)\,Q(\dd y)=\ell(w).
\]
The bound also holds for randomized rules. The Bayes accuracy is
therefore $\ell(w)$, or $\theta(A)/|A|$ for a uniform prior on $A$.
From such accuracies on selected subsets, Proposition~\ref{prop:lower}
gives the sharp lower bound at any prior.

Under the uniform prior on $D$ the posterior vector is
$\Pi=(\frac1d\,\dd P_j/\dd M)_{j\in D}$. Since
$\dd M/\dd Q=d^{-1}\sum_k\eta_k$, we have
$\Pi_j=\eta_j/\sum_k\eta_k$ $M$-almost surely. On the set where
the denominator vanishes, all terms in the original maximum vanish.
Changing measure from $Q$ to $M$ therefore gives
\begin{equation}\label{eq:posterior}
    \ell(x)=d\,\E_M\max_j x_j\Pi_j,\qquad H/d=\Law_M(\Pi).
\end{equation}
Hence the normalized angular measure is the distribution of the
posterior under the uniform prior. This is the canonical representation
of a statistical experiment \citep{Blackwell1951,Torgersen1991}.

\paragraph{Comparison of experiments.}
An experiment dominates another in Blackwell's order if one Markov
kernel transforms the first family of laws into the second, with the
same kernel for every $j$ \citep{Blackwell1953}. On standard Borel
observation spaces this is equivalent to convex order of the
normalized angular laws, with the dominating experiment having the
larger law in convex order. Here is a short argument. Under a
randomization the output posterior is the conditional expectation of
the input posterior given the output. Conversely, if $H_1/d\ge_{\cx}H_2/d$,
\citet{Strassen1965} gives $V\sim H_1/d$ and $U\sim H_2/d$ with
$\E[V\mid U]=U$. The conditional distribution of $U$ given $V$
transforms $v_j H_1(\dd v)$ into $u_j H_2(\dd u)$ since
\[
      d\,\E[V_j\one_{\{U\in C\}}]=d\,\E[U_j\one_{\{U\in C\}}].
\]
This gives the required posterior law under each label. To recover
the second observation, draw it from its conditional law given the
posterior under the uniform mixture. The same kernel works for every
$j$ since $\dd P_j/\dd M=d\Pi_j$ depends only on the posterior.

Consequently, equality of $\ell$ is equivalent to Blackwell
equivalence on these spaces. For binary experiments pointwise ordering of
$\ell$ suffices for dominance by~\eqref{eq:pickands}. The three
laws of Proposition~\ref{thm:perturb} give ordered accuracies for every
prior, while their experiments are pairwise incomparable in Blackwell's
order by Proposition~\ref{prop:rigid}.

\paragraph{Prescribed extremal coefficients.}
The model in~\eqref{eq:TM} corresponds to observing a nonempty subset
$B$ with probabilities $P_j^\theta(\{B\})=\tau_B\one_{\{j\in B\}}$.
The layers in Theorem~\ref{thm:coupling} give an explicit
way to recover any experiment with these extremal coefficients.
To see how to choose the kernel, draw $X$ from $M$ and, given
$X=x$, choose $B$ with probability $|B|l_B(\Pi(x))$ as in the
proof of Theorem~\ref{thm:coupling}. Since $\Pi(X)$ has law $H/d$,
the probability of choosing $B$ is $|B|\tau_B/d$. For $\tau_B>0$,
the conditional law of $X$ given this choice is therefore
\[
 K(B,C)=\frac{\int_C |B|l_B(\Pi(x))\,M(\dd x)}{|B|\tau_B/d}
       =\frac{d}{\tau_B}\int_C l_B(\Pi(x))\,M(\dd x).
\]
Take $K(B,\cdot)=M$ for the unused rows. Summing the layers containing
$j$ shows that the same kernel works for every label, since
\[
 \sum_{B\ni j}\tau_B K(B,C)
   =d\int_C\sum_{B\ni j}l_B(\Pi(x))\,M(\dd x)
   =d\int_C\Pi_j(x)\,M(\dd x)=P_j(C).
\]
This proves dominance on any observation space.

When each component of the inclusion graph is a chain,
Theorem~\ref{thm:least} gives a least informative experiment on
arbitrary observation spaces. Given an observation, report the
component $C$ containing the support of its posterior vector $\Pi$,
with any fixed choice on the exceptional $M$-null set. The sets
$S_C$ in the proof of that theorem are measurable. Under label $j$
the probability of reporting $C$ is
\[
   d\,\E_M[\Pi_j\one_{\{\Pi\in S_C\}}]
      =\int_{S_C}u_j\,H(\dd u)=z_{C,j}.
\]
Thus every compatible experiment yields the same component
experiment by a deterministic rule. Conversely, a least informative
experiment would minimize the success probability at every prior
and hence $\ell$ at every weight. The chain condition is therefore
necessary as well.

\paragraph{Gaussian laws.}
For $P_j=N_p(\mu_j,\Sigma)$, with $\Sigma$ positive definite, formula~\eqref{eq:smith} identifies
the squared Mahalanobis distance with $\Gamma_{ij}$, and the derivative
in~\eqref{eq:sites} is the probability of a correct decision under $P_j$
at positive priors and distinct means. For two equally likely laws the optimal overall
probability is $\Phi(\sqrt{\Gamma_{ij}}/2)$. More generally,
Proposition~\ref{prop:ident} shows that one optimal success probability per pair
at known positive priors determines the accuracy for every prior on
the full set of Gaussian laws. At equal priors the bivariate identity returns
us to the call price in~\eqref{eq:atm}. If $p_{ij}^{\rm Bayes}$ is
the optimal probability of a correct decision and $\sigma\sqrt T=\sqrt{\Gamma_{ij}}$,
then
\[
     2p_{ij}^{\rm Bayes}-1=\theta(\{i,j\})-1=e^{rT}C_0(F,F)/F .
\]

\section*{Acknowledgement}

The authors thank Lutz D\"umbgen for drawing their attention to the
connection with classification.

\section*{Statements and Declarations}
\noindent\textbf{Data availability.} The results are theoretical.
No datasets were generated or analysed in this study.

\smallskip\noindent\textbf{Use of generative AI.} ChatGPT assisted with
the exposition and the development of mathematical arguments,
including the variogram
equations and comparison bound, the entropy and identification
arguments, the spectral perturbations, the
bounds at fixed extremal coefficients, the statistical interpretation,
and the figures.


\renewcommand{\bibfont}{\small}
\setlength{\bibsep}{4pt plus 1pt minus 1pt}


\end{document}